\documentclass[11pt,reqno]{amsart}

\usepackage{amsmath,amssymb,mathtools}
\usepackage[margin=1.15in]{geometry}
\usepackage[hidelinks]{hyperref}

\hypersetup{
 pdftitle={Local Boundary Gap Phenomena for Classical Bounded Symmetric Domains},
 pdfauthor={Yun Gao},
 pdfkeywords={bounded symmetric domain, Shilov boundary, gap phenomenon,
 orthogonality, Levi form, Hopf boundary lemma}
}

\newcommand{\C}{\mathbb C}
\newcommand{\rankop}{\operatorname{rank}}
\newcommand{\R}{\mathbb R}
\newcommand{\Skew}{\operatorname{Skew}}
\newcommand{\Sym}{\operatorname{Sym}}
\newcommand{\Herm}{\operatorname{Herm}}
\newcommand{\diag}{\operatorname{diag}}
\DeclareMathOperator{\Ree}{Re}
\DeclareMathOperator{\Imm}{Im}

\newtheorem{theorem}{Theorem}[section]
\newtheorem{proposition}[theorem]{Proposition}
\newtheorem{lemma}[theorem]{Lemma}
\newtheorem{corollary}[theorem]{Corollary}
\theoremstyle{definition}

\theoremstyle{remark}
\newtheorem{remark}[theorem]{Remark}

\title[Local boundary gap phenomena]{Local Boundary Gap Phenomena for Classical Bounded Symmetric Domains}
\author{Yun Gao}
\thanks{School of Mathematical Sciences, Shanghai Jiao Tong University, Shanghai,
	People's Republic of China. \textbf{Email:}~gaoyunmath@sjtu.edu.cn.
	Supported by the NSFC under Grant No.~12471042 and~12471078.}

\date{}

\makeatletter
\@ifundefined{subjclassname@2020}{%
  \@namedef{subjclassname@2020}{%
    \textup{2020} Mathematics Subject Classification}%
}{}
\makeatother

\begin{document}
\begin{abstract}
Let $D$ and $D'$ be irreducible classical bounded symmetric domains.
Let $F$ be a germ of a holomorphic map between their compact duals
taking an open piece of the Shilov boundary of $D$ into that of $D'$.
We assume neither properness nor any immersion or transversality
condition at the boundary.

Suppose that neither $D$ nor $D'$ is of tube type. For certain
dimension ranges, we prove that there is a fixed null subspace $K$
such that $K\subset F(x)\subset K^\perp$ for all $x$ near the given
boundary point. For rectangular domains of Type~I and domains of
Type~II of odd order, we obtain sharp lower bounds for $\dim K$.
We also give sharp bounds for maps from either family to the other.
If the lower bound for $\dim K$ is positive, $F$ cannot be the
extension of a proper holomorphic map from $D$ to $D'$.
To find $K$, we compare the complexified Levi forms at one point and
its image. We then use attached analytic discs and the Hopf boundary
lemma to show that every $F(x)$ contains $K$.

If only $D'$ is of tube type, then $F$ is constant. For $D$ of tube
type and any $D'$, we construct such a germ mapping nearby interior
points of $D$ into $D'$. Its image spans the ambient projective space
of the standard embedding of the compact dual of $D'$.
\end{abstract}
\maketitle

\section{Introduction}

Let $B^n$ denote the unit ball in $\C^n$ and let $F:B^n\to B^N$
be a proper holomorphic map. The gap problem for balls asks for
which $n$ and $N$ we can reduce the target of every such map to
a ball of dimension less than $N$ by composing with automorphisms.

For $n\ge2$ and $n\le N\le2n-2$, Huang~\cite{Huang99} proved
that $F$ is equivalent to the linear inclusion if $F$ is $C^2$
up to the boundary. Suppose $F$ is $C^3$ up to the boundary.
If $n\ge4$ and $2n+1\le N\le3n-4$, we can take $B^{2n}$ as the
target by the result of Huang--Ji--Xu~\cite{HJX06}. If $n>7$ and
$3n+1\le N\le4n-7$, Huang--Ji--Yin~\cite{HJY14} proved that we
can take $B^{3n}$.

We consider the local gap problem for irreducible classical
bounded symmetric domains. Let $p$ be a Shilov boundary point of
the source and let $F$ be a holomorphic map from a neighborhood
of $p$ in its compact dual to the compact dual of the target.
We assume that $F$ maps an open piece of the
Shilov boundary containing $p$ into the Shilov boundary of the
target. We allow $dF$ to be singular. Even an interior point
may be mapped to a boundary point. If the source is not of tube
type, we estimate $F$ at a nearby interior point by taking a
small analytic disc centered there with boundary in the given piece.

We denote by $G(a,b)$ the Grassmannian of $a$-planes in $\C^b$.
On $\mathbb C^{r,s}=\C^{r+s}$ we consider the Hermitian form
\[
 \langle\xi,\eta\rangle_{r,s}=\xi I_{r,s}\eta^H,\qquad
 I_{r,s}=\diag(I_r,-I_s),\qquad A^H=\overline A^{\,t}.
\]
For $r\le s$, we write
\[
 \mathcal D^{\mathrm I}_{r,s}
 =\{V\in G(r,r+s):\langle\cdot,\cdot\rangle_{r,s}|_V>0\},\qquad
 \mathcal S^{\mathrm I}_{r,s}
 =\{V\in G(r,r+s):\langle\cdot,\cdot\rangle_{r,s}|_V=0\},
\]
where $\mathcal D^{\mathrm I}_{r,s}$ and $\mathcal S^{\mathrm I}_{r,s}$
are the domain of Type~I and its Shilov boundary, respectively.
We call a subspace null if the Hermitian form vanishes identically
on it. Note that both sets are contained in the coordinate chart
\[
 Z\longmapsto V_Z=\{(u,uZ):u\in\C^r\},\qquad Z\in\C^{r\times s},
\]
since the projection onto the first $r$ coordinates is an
isomorphism on each of the planes in question. Indeed, an
$r$-plane on which the form is nonnegative can intersect
$\{0\}\times\C^s$ only at $0$. With respect to the basis of
$V_Z$ consisting of the rows of $(I_r,Z)$, the Hermitian form
has matrix $I_r-ZZ^H$. Thus we can identify
$\mathcal D^{\mathrm I}_{r,s}$ with the set of $Z$ such that
$I_r-ZZ^H>0$, and $\mathcal S^{\mathrm I}_{r,s}$ with the set
of $Z$ such that $ZZ^H=I_r$.

For two subspaces $V,W$, we write $V\perp W$ if every vector
of $V$ is orthogonal to every vector of $W$. By pairing the
rows of $(I_r,Z)$ with those of $(I_r,W)$, we see that
$V_Z\perp V_W$ if and only if $I_r-ZW^H=0$.

Let $F$ be a map into $G(r',r'+s')$. We will write
$F(V_Z)=V_{f(Z)}$ in the above coordinates. We are interested
in the largest possible dimension of a null subspace $K$ with
\[
 K\subset V_{f(Z)}\subset K^\perp
\]
for all $Z$ near the given point. Let $d=\dim K$. Then
$K^\perp/K$ has signature $(r'-d,s'-d)$ and
$\dim(V_{f(Z)}/K)=r'-d$. So by taking the quotient we can
reduce both $r'$ and $s'$ by $d$. In terms of matrices, this
amounts to deleting a constant unitary block of size $d$
from $f(Z)$. For fixed $r,s,r',s'$, we ask how large a block
we can delete for every $F$. To prove sharpness, we only need
to find one $F$ for which we cannot delete a larger block.
For Type~II of odd order the constant block is skew-unitary.

For results on proper holomorphic maps and CR maps in the case
$2\le\rankop\Omega\le\rankop\Omega'$, see Chan
\cite{Ch1, Ch2}, Henkin--Novikov \cite{HN}, Kim \cite{Kim1}, Kim--Mok--Seo
\cite{KMS}, Kim--Zaitsev \cite{KZ13, KZ15}, Mok \cite{Mok}, Mok--Tsai \cite{MT},
Mok--Ng--Tu \cite{MNT}, Ng \cite{Ng1, Ng2, Ng3}, Seo \cite{Seo1, Seo2, Seo3}, and Tu
\cite{Tu1, Tu2}.

Kim--Zaitsev \cite[Theorem~1.1]{KZ13} proved that if
$s>r>1$, $s'>r'$ and $s'-r'<2(s-r)$, then every smooth CR embedding
between open pieces of $\mathcal S^{\mathrm I}_{r,s}$ and
$\mathcal S^{\mathrm I}_{r',s'}$ is equivalent to the standard block
embedding under automorphisms of the source and the target. They used
Cartan's method of moving frames. In our case, the restriction of $F$
to the Shilov boundary need not be an immersion.

In~\cite[Proposition~2.5]{Gao25}, we proved that a holomorphic
map defined near a null point of the Grassmannian preserves
orthogonality locally if it maps null points to null points.
Suppose that $s\ge3$ and $2\le r'\le s'$. In the case of a ball,
we proved in~\cite[Theorem~1.1]{GaoGap} that for any smooth CR
map between connected open pieces of $\mathcal S^{\mathrm I}_{1,s}$
and $\mathcal S^{\mathrm I}_{r',s'}$, we can choose automorphisms
of the source and the target so that the map has an identity
block of size $r'-k$ if $0\le k<r'$ and
\[
 k(s-1)\le s'-r'<(k+1)(s-1).
\]
Thus even when the source is a ball we can ask how far we can
reduce the dimension of a Grassmannian target of higher rank.

Let $\Omega,\Omega'$ be irreducible bounded symmetric domains with
$2\le\rankop\Omega'<2\rankop\Omega-1$. Kim--Mok--Seo
\cite[Theorem~1.2]{KMS} proved that every proper holomorphic map
$F:\Omega\to\Omega'$ is equivalent under automorphisms to a map of the form
\[
 F=\imath\circ(F_1,F_2),
\]
provided that the two domains are of the same type or that
$\Omega$ is of Type~III and $\Omega'$ is of Type~I. Here
$\Omega'_1,\Omega'_2$ are bounded symmetric domains and
$\imath:\Omega'_1\times\Omega'_2\to\Omega'$ is a totally geodesic
holomorphic isometric embedding for suitably normalized canonical
K\"ahler--Einstein metrics. The map $F_1:\Omega\to\Omega'_1$ is
a standard embedding and $F_2:\Omega\to\Omega'_2$ is holomorphic.
We allow $\Omega'_2$ to be a point.

Let $F:\mathcal D^{\mathrm I}_{r,s}\to\mathcal D^{\mathrm I}_{r',s'}$
be a proper holomorphic map with $r,r'\ge2$. Suppose that $F$
has a $C^2$ extension near a Shilov boundary point and
preserves the Shilov boundary there. Kim~\cite[Theorem~1.2]{KimDuke}
proved that $F$ has the above decomposition with $F_1$ proper
rational and $F_2$ nonproper holomorphic. If $r<s$, then $F$ is
rational.

For $r\ge2$ we obtain the same intervals as for $r=1$ by replacing
$s-1$ by $s-r$. Here $F$ need not be an embedding.

\begin{theorem}\label{thm:main}
	Let $s>r\ge2$ and $s'>r'\ge1$. Let $\mathcal U\subset G(r,r+s)$ be a
	connected open neighborhood of a point of $\mathcal S^{\mathrm{I}}_{r,s}$.
	Suppose that $F:\mathcal U\to G(r',r'+s')$ is a holomorphic map satisfying
	\[
	F(\mathcal U\cap\mathcal S^{\mathrm{I}}_{r,s})
	\subset\mathcal S^{\mathrm{I}}_{r',s'}.
	\]
	If there is an integer $k\ge1$ such that
	\begin{equation}\label{eq:gap}
		k(s-r)\le s'-r'<(k+1)(s-r)\quad\text{and}\quad r'>kr,
	\end{equation}
	then there exists a fixed null subspace $K\subset\mathbb C^{r',s'}$ of
	dimension $d=r'-kr$ such that
	\[
	F(\mathcal U)\subset
	\{V\in G(r',r'+s'):K\subset V\subset K^\perp\}
	\simeq G(kr,2kr+s'-r').
	\]
\end{theorem}

The above isomorphism maps $V$ to $V/K$. The induced form on
$K^\perp/K$ has signature $(kr,kr+s'-r')$. Hence we obtain a
holomorphic map
\[
F_0:\mathcal U\longrightarrow G(kr,K^\perp/K),\qquad
F_0(x)=F(x)/K.
\]
Let $f$ and $f_0$ be the matrix representatives of $F$ and $F_0$ on a
coordinate neighborhood $\mathcal U_c$ of the given point. By unitary
changes of the rows and columns in the target, we can write
\begin{equation}\label{eq:main-block}
	f(Z)=\operatorname{diag}\bigl(I_d,f_0(Z)\bigr),\qquad
	f_0(\mathcal U_c\cap\mathcal S^{\mathrm{I}}_{r,s})
	\subset\mathcal S^{\mathrm{I}}_{kr,kr+s'-r'}.
\end{equation}
In fact, it follows from Proposition~\ref{prop:fixed-incidence}
that we can find $\bigcap_{x\in\mathcal U}F(x)$ from the kernel
of the inward normal matrix at any one point of the Shilov
boundary in $\mathcal U$.

For Type~II we write
\[
\Skew_N(\C)=\{Z\in\C^{N\times N}:Z^t=-Z\},\qquad
\mathcal D^{\mathrm{II}}_N
=\{Z\in\Skew_N(\C):I_N-ZZ^H>0\}.
\]
Let $X_N\subset G(N,2N)$ be the compact dual of
$\mathcal D^{\mathrm{II}}_N$. In the standard chart we write
$Z\mapsto V_Z$ for $Z\in\Skew_N(\C)$ (see \cite[Section~2.2]{KMS}).
We take orthogonal complements with respect to
$h_N=\langle\cdot,\cdot\rangle_{N,N}$. The domain
$\mathcal D^{\mathrm{II}}_N$ has rank $\lfloor N/2\rfloor$ and
consists of the planes in $X_N$ on which $h_N$ is positive definite.
A plane in $X_N$ belongs to the Shilov boundary
$\mathcal S^{\mathrm{II}}_N$ if and only if the restriction of $h_N$
to the plane is positive semidefinite of nullity $2\lfloor N/2\rfloor$.

To write the maps in matrix form, let
\[
J=\begin{pmatrix}0&1\\-1&0\end{pmatrix},\qquad
J_\ell=\operatorname{diag}(\underbrace{J,\ldots,J}_{\ell\text{ copies}}),\qquad
E_\ell=\operatorname{diag}(J_\ell,0).
\]

For domains of Type~II of odd order we have the following analogue
of Theorem~\ref{thm:main}.

\begin{theorem}\label{thm:odd}
	Let $2\le n<m$ and let $\mathcal{U}\subset X_{2n+1}$ be a connected
	open neighborhood of a point in $\mathcal S^{\mathrm{II}}_{2n+1}$.
	If a holomorphic map $F:\mathcal{U}\to X_{2m+1}$ satisfies
	\[
	F(\mathcal{U}\cap\mathcal S^{\mathrm{II}}_{2n+1})
	\subset\mathcal S^{\mathrm{II}}_{2m+1},
	\]
	then there exists a fixed $2(m-n)$-dimensional null space
	$K\subset\mathbb C^{2m+1,2m+1}$ such that
	\[
	F(\mathcal{U})\subset
	\{V\in X_{2m+1}:K\subset V\subset K^\perp\}
	\simeq X_{2n+1}.
	\]
\end{theorem}

Again the isomorphism is given by $V\mapsto V/K$. The form induced by
$h_{2m+1}$ on $K^\perp/K$ has signature $(2n+1,2n+1)$. Thus we have
\[
F_0:\mathcal{U}\longrightarrow X_{2n+1},\qquad F_0(x)=F(x)/K.
\]
Let $f$ and $g$ be the matrix representatives of $F$ and $F_0$ on a
coordinate neighborhood $\mathcal U_c$ of the given point. After a
unitary congruence in the target, we have
\begin{equation}\label{eq:odd-block}
	f(Z)=\operatorname{diag}\bigl(J_{m-n},g(Z)\bigr),\qquad
	g(\mathcal{U}_c\cap\mathcal S^{\mathrm{II}}_{2n+1})
	\subset\mathcal S^{\mathrm{II}}_{2n+1}.
\end{equation}

By~\cite[Section~9]{Clerc}, the only irreducible classical bounded
symmetric domains which are not of tube type are
$\mathcal D^{\mathrm I}_{r,s}$ with $r<s$ and
$\mathcal D^{\mathrm{II}}_{2n+1}$. The smaller Grassmannians in
Theorems~\ref{thm:main} and~\ref{thm:odd} are of the form described
in~\cite[Section~2.2]{KMS}. The examples in Section~\ref{sec:proofs}
show that in both cases we cannot increase the size of the
constant block in general.

Suppose now that the source and the target are of different
types. We write $a$ for the difference between the numbers of
columns and rows when the source is of Type~I and $b$ for this
difference when the target is of Type~I.

\begin{theorem}\label{thm:mixed}
Let $a,b,r,m,n,p\ge 1$ be integers. For each pair of domains in the
following table, let $F$ be a germ of a holomorphic map between their
compact duals preserving the Shilov boundary. Then we can reduce the
target of $F$ to a domain of rank at most $k$, where
\[
\renewcommand{\arraystretch}{1.35}
\begin{array}{ccc}
\text{source} & \text{target} & k \\[2pt]
\mathcal D^{\mathrm I}_{r,r+a} & \mathcal D^{\mathrm{II}}_{2m+1} &
\begin{cases}
\min\{m,r\} & a=1,\\
1 & a=2,\\
0 & a\ge 3
\end{cases} \\[3pt]
\mathcal D^{\mathrm{II}}_{2n+1} & \mathcal D^{\mathrm I}_{p,p+b} &
\min\{p,\lfloor b/2\rfloor\}.
\end{array}
\]
More precisely, up to an automorphism of the target, $F$ is given by
$\diag(J_{m-k},g)$ in the first case and
$\diag(I_{p-k},g)$ in the second. In both cases $g$ preserves the
corresponding Shilov boundary. If $k=0$, then $F$ is constant.
Both estimates are sharp.
\end{theorem}

If $k$ is less than the rank of the target, the constant block
has positive size. No image plane is positive in this case because
all the image planes contain a common nonzero null subspace.
On the other hand, for $k>0$ the maps $g$ in Section~\ref{sec:mixed}
take nearby interior points into the smaller domain.
So there is a germ taking interior points to interior points
if and only if $k$ is the rank of the target. In the first row
of the table this happens for $a=1$
and $r\ge m$, or for $a=2$ and $m=1$. In the second row it
happens for $b\ge2p$. For $a\ge3$ in the first row and $b=1$
in the second, we have $k=0$ and every germ is constant. The
two rows agree for $\mathcal D^{\mathrm{II}}_3\simeq B^3
=\mathcal D^{\mathrm I}_{1,3}$.

It remains to consider the case where at least one of the two domains
is of tube type.

\begin{theorem}\label{thm:mixed-tube}
Let $D$ and $D'$ be irreducible classical bounded symmetric domains and
let $p$ be a Shilov boundary point of $D$. Consider germs at $p$ of
holomorphic maps $F$ between the compact duals of $D$ and $D'$ which
preserve the Shilov boundary.
\begin{enumerate}
\item If $D$ is not of tube type and $D'$ is of tube type, then every
such $F$ is constant.
\item If $D$ is of tube type, then for every $p$ there exists such a
germ $F$ which maps nearby interior points of $D$ into $D'$ and whose
image spans the ambient projective space of the standard nondegenerate
projective embedding of the compact dual of $D'$.
\end{enumerate}
\end{theorem}

In the second case the image cannot lie in a smaller standard
target if its compact dual lies in a proper projective linear
subspace. This holds, for instance, for smaller Lie balls.

Here $F$ need not be proper and its restriction to the Shilov
boundary need not be an immersion. Hence the usual arguments
using invariant metrics or Cartan's moving frames do not apply
directly. We estimate $\dim K$ by comparing the complexified
Levi forms at $p$ and $F(p)$. In Type~I we differentiate the
polarized identity for orthogonal maps between Grassmannians
\cite{Gao25,GaoGap}. Following Kim and Zaitsev
\cite[proof of Lemma~4.1]{KZ13}, we take matrices with only one
nonzero column to obtain orthogonal vectors. From this and
Choi's matrix criterion~\cite{Choi} we get a bound on the rank
of the matrix in the normal direction. For Type~II of odd order
and for maps between the two types, we use the Levi forms and
the antiunitary map $j_m$ for Type~II. For maps from Type~II
to Type~I we also study a pencil of matrices.

We find $K$ at $p$ and have to show that $K\subset F(x)$ for all
$x$ near $p$. Let $Z$ be an interior point near $p$. By the singular
value decomposition for Type~I and Youla's normal form for
Type~II of odd order, we construct a polynomial disc centered
at $Z$ with boundary in the given piece of the Shilov boundary.
Applying the maximum principle on this disc, we get
$I-f(Z)f(Z)^H\ge0$. For a vector in the kernel of the normal
matrix, the normal derivative in the Hopf boundary lemma is zero.
It follows from this lemma and the maximum principle that the
corresponding row of $f$ is constant.

When only the target is of tube type, its Shilov boundary is totally
real. In this case we prove that the map is constant by taking Lie
brackets of CR vector fields on the source. When the source is of
tube type, we construct the maps in Theorem~\ref{thm:mixed-tube}
by Hermite interpolation in real analytic coordinates on the Shilov
boundary of the target.

\section{Orthogonality and Levi forms}\label{sec:orthogonal-levi}

We use orthogonality on $G(r,r+s)$ as in~\cite{Gao25,GaoGap}.
Let the rows of $A_V,A_W$ be bases of $V,W\in G(r,r+s)$,
respectively. We have
\[
 V\perp W\quad\Longleftrightarrow\quad A_VI_{r,s}A_W^H=0.
\]
Multiplying $A_V,A_W$ on the left by nonsingular matrices does
not change this condition. Taking $A_V=(I_r,Z)$ and $A_W=(I_r,W)$,
we get $V_Z\perp V_W$ if and only if $I_r-ZW^H=0$.

Take a connected coordinate neighborhood $\mathcal U_c$ of the
given boundary point, small enough that we can write
$F(V_Z)=V_{f(Z)}$ for $Z\in\mathcal U_c$.

\subsection{Type I}
\label{sec:Levi}

Fix $Z_0\in\mathcal U_c\cap\mathcal S^{\mathrm I}_{r,s}$.
We can complete the rows of $Z_0$ to a unitary matrix, and
similarly for $f(Z_0)$. Multiplying on the right by the inverses
of these two matrices, respectively, we may assume that
\[
Z_0=(I_r,0),\qquad f(Z_0)=(I_{r'},0).
\]
Write $Z=(A,B)$, where $A\in\C^{r\times r}$ and
$B\in\C^{r\times(s-r)}$, and set
\[
\rho(Z,\overline Z):=I_r-AA^H-BB^H,
\]
where we write $\rho(Z)$ for short. Identifying the
complexification of $\operatorname{Herm}_r$ with
$\C^{r\times r}$, we have, for any $(1,0)$ vector
$(\dot A,\dot B)$ at $Z$,
\[
(\partial\rho)_Z(\dot A,\dot B)=-\dot A A^H-\dot B B^H.
\]
When we evaluate the right hand side at $Z_0$, we get $-\dot A$
for every $\dot B$. Hence
\[
T_{Z_0}^{1,0}\mathcal S^{\mathrm{I}}_{r,s}
=\{(0,X):X\in \C^{r\times (s-r)}\}
\simeq \C^{r\times (s-r)}.
\]
See also~\cite{KZ13} and~\cite{KimDuke} for the description of
this space in terms of adapted frames.

For $X,Y\in\C^{r\times(s-r)}$, we take the Levi form to be
\[
\mathcal L_{Z_0}(X,\overline Y)
:=-(\partial\bar\partial\rho)_{Z_0}
\bigl((0,X),\overline{(0,Y)}\bigr).
\]
Differentiating $-BB^H$ first in $X$ and then in $\overline Y$,
we obtain $-XY^H$. Thus
\begin{equation}\label{eq:source-Levi}
	\mathcal L_{Z_0}(X,\overline Y)=XY^H.
\end{equation}
Here we use a slightly different sign convention and
normalization from those in~\cite{KZ13}.

For real $t$, we have
\[
\rho(I_r+t\dot A,t\dot B)
=-t(\dot A+\dot A^H)-t^2(\dot A\dot A^H+\dot B\dot B^H),
\]
from which we obtain
\[
d\rho_{Z_0}(\dot A,\dot B)=-(\dot A+\dot A^H).
\]
For any $H\in\operatorname{Herm}_r$,
\[
d\rho_{Z_0}(-H/2,0)=H,
\]
and hence $d\rho_{Z_0}$ has real rank $r^2$. Thus the $r^2$
independent real equations in $\rho=0$ define
$\mathcal S^{\mathrm I}_{r,s}$ near $Z_0$ as a real analytic
submanifold of codimension $r^2$, with
\[
T_{Z_0}\mathcal S^{\mathrm{I}}_{r,s}=\ker d\rho_{Z_0}.
\]

By Gao~\cite{Gao25}, a holomorphic map between open sets of
the Grassmannians which takes null planes to null planes
preserves orthogonality locally near a null plane.
For the Levi form calculation we need the coefficients of
$I_r-ZW^H$ in the following identity.

\begin{proposition}\label{prop:polarized-factorization}
	For some connected open neighborhood $\mathcal U_{c,0}\subset
	\mathcal U_c$ of $Z_0$ there are complex linear maps
	\[
	\mathcal M_{Z,\overline W}:\C^{r\times r}\longrightarrow \C^{r'\times r'},
	\qquad Z,W\in \mathcal U_{c,0},
	\]
	depending holomorphically on $(Z,\overline W)$, such that
	\begin{equation}\label{eq:polarized-factor}
		\mathcal M_{Z,\overline W}\bigl(I_r-ZW^H\bigr)
		=I_{r'}-f(Z)f(W)^H.
	\end{equation}
\end{proposition}

\begin{proof}
Regard $Z$ and $\overline W$ as independent variables and write
	\[
	\rho(Z,\overline W):=I_r-ZW^H,
	\qquad
	\mathcal G(Z,\overline W):=I_{r'}-f(Z)f(W)^H.
	\]
Then $\rho$ and $\mathcal G$ are holomorphic near
$(Z_0,\overline Z_0)$. For $\overline W=\overline Z_0$ we have
$\rho=I_r-A$. In particular,
	\[
	D_Z\rho_{(Z_0,\overline Z_0)}(\dot A,0)=-\dot A.
	\]
It follows that $d\rho$ has rank $r^2$ at $(Z_0,\overline Z_0)$ and
	\[
	\mathcal X:=\{(Z,\overline W)\in\C^{r\times s}\times\C^{r\times s}: ZW^H=I_r\}
	\]
is a complex manifold of dimension $m=2rs-r^2$ near
$(Z_0,\overline Z_0)$. We claim that $\mathcal G|_{\mathcal X}=0$
near this point.

Since $\dim_\R\mathcal S^{\mathrm I}_{r,s}=2rs-r^2=m$, we can
take a real analytic parametrization $Z=\psi(t)$ of
$\mathcal S^{\mathrm I}_{r,s}$ near $Z_0$ with $t\in\R^m$ and
$\psi(0)=Z_0$. Let
	\[
	J(t):=\bigl(\psi(t),\overline{\psi(t)}\bigr)
	\]
and denote by $J^\C$ the holomorphic extension of $J$ obtained
from its power series at $0$. For real $t$ near $0$, both
$\psi(t)$ and $f(\psi(t))$ belong to the respective Shilov
boundaries. So $\rho\circ J$ and $\mathcal G\circ J$ vanish
identically. By the identity theorem applied to one variable at
a time, we have $\rho\circ J^\C=0$ and $\mathcal G\circ J^\C=0$
near $0$.

The $m$ columns of $dJ_0$ are linearly independent over $\R$.
Since they lie in $\{(V,\overline V): V\in\C^{r\times s}\}$,
which is totally real, they are linearly independent over $\C$
as well. As $\dim_\C\mathcal X=m$, it follows from the inverse
function theorem that $J^\C$ maps a neighborhood of $0$
biholomorphically onto a neighborhood of $(Z_0,\overline Z_0)$
in $\mathcal X$. We have thus proved that
	\begin{equation}\label{eq:polarized-boundary}
		\mathcal G(Z,\overline W)=0
		\quad\text{whenever}\quad
		\rho(Z,\overline W)=0,
	\end{equation}
	for all $(Z,\overline W)$ sufficiently close to $(Z_0,\overline Z_0)$.

We will use the $r^2$ entries of $\rho$ and the entries of
$B$ and $\overline W$ as local coordinates. In fact, writing
$W=(C,D)$, we can solve for $A$ explicitly, namely,
$A=(I_r-\rho-BD^H)(C^H)^{-1}$. Here the inverse exists since
$C=I_r$ at $W=Z_0$. For simplicity, let $\eta=(B,\overline W)$
and write $\mathcal G=\widehat{\mathcal G}(\rho,\eta)$.
By~\eqref{eq:polarized-boundary}, $\widehat{\mathcal G}(0,\eta)=0$.
Hence every entry of $\widehat{\mathcal G}$ is in the ideal
generated by the entries of $\rho$. In fact, we can compute
the coefficients by integrating along the segment from $(0,\eta)$
to $(\rho,\eta)$ in a small polydisc. We have
	\[
	\widehat{\mathcal G}(\rho,\eta)
	=\int_0^1 D_\rho\widehat{\mathcal G}(t\rho,\eta)[\rho]\,dt.
	\]
We now replace the last $\rho$ in the integrand by an arbitrary
$T\in\C^{r\times r}$ and define
	\begin{equation}\label{eq:explicit-M}
		\mathcal M_{Z,\overline W}(T)
		:=\int_0^1
		D_\rho\widehat{\mathcal G}\bigl(t\rho(Z,\overline W),
		\eta(Z,\overline W)\bigr)[T]\,dt.
	\end{equation}
From this expression we see that $\mathcal M_{Z,\overline W}$
is linear in $T$ and its coefficients are holomorphic in
$(Z,\overline W)$. For $T=\rho(Z,\overline W)$ we get
\eqref{eq:polarized-factor} for all $Z,W$ in a sufficiently
small connected neighborhood $\mathcal U_{c,0}$ of $Z_0$.
\end{proof}

Put $\mathcal M_Z=\mathcal M_{Z,\overline Z}$. For $W=Z$,
\eqref{eq:polarized-factor} becomes
\begin{equation}\label{eq:defining-factor}
	\mathcal M_Z\bigl(I_r-ZZ^H\bigr)
	=I_{r'}-f(Z)f(Z)^H.
\end{equation}
For $r=r'=1$, \eqref{eq:defining-factor} is the usual scalar multiplier identity for
proper maps. The coefficients of $\mathcal M_Z$ are real analytic
in $Z$. In particular $\lim_{Z\to Z_0}\mathcal M_Z=\mathcal M_{Z_0}$.

Although the coordinates used to define $\mathcal M_Z$ need not
be unique, $\mathcal M_{Z_0}$ is determined by $f(Z_0)$ and
$df_{Z_0}$. In fact, differentiating~\eqref{eq:defining-factor}
at $Z_0$ in a real direction $\dot Z$, we obtain
\[
d(I_{r'}-ff^H)_{Z_0}(\dot Z)
=(d\mathcal M)_{Z_0}(\dot Z)\bigl(\rho(Z_0)\bigr)
+\mathcal M_{Z_0}\bigl(d\rho_{Z_0}(\dot Z)\bigr).
\]
The first term is zero since $\rho(Z_0)=0$. Thus
\[
d(I_{r'}-ff^H)_{Z_0}
=\mathcal M_{Z_0}\circ d(I_r-ZZ^H)_{Z_0}.
\]
Taking $\dot Z=(-H/2,0)$, we obtain $\mathcal M_{Z_0}(H)$ for
each $H\in\operatorname{Herm}_r$. Since any complex matrix is of
the form $H_1+iH_2$ with $H_1,H_2$ Hermitian, this determines
$\mathcal M_{Z_0}$.

The differential $df_{Z_0}$ takes complex tangent vectors to
complex tangent vectors because $f$ maps a neighborhood of
$Z_0$ in $\mathcal S^{\mathrm I}_{r,s}$ into
$\mathcal S^{\mathrm I}_{r',s'}$. Hence there is a unique
linear map
\[
L_{Z_0}:\C^{r\times (s-r)}\longrightarrow \C^{r'\times (s'-r')}
\]
such that
\[
df_{Z_0}(0,X)=(0,L_{Z_0}(X)).
\]
\begin{lemma}\label{lem:Levi}
For $X,Y\in \C^{r\times (s-r)}$, we have
\begin{equation}\label{eq:Levi-natural}
 L_{Z_0}(X)L_{Z_0}(Y)^H=\mathcal M_{Z_0}(XY^H).
\end{equation}
\end{lemma}

\begin{proof}
Apply $-\partial\bar\partial$ to \eqref{eq:defining-factor} at
$Z_0$ in the directions $(0,X)$ and $(0,Y)$. Since
\[
 \rho(Z_0)=0,\qquad
 (\partial\rho)_{Z_0}(0,X)=0,\qquad
 (\bar\partial\rho)_{Z_0}\bigl(\overline{(0,Y)}\bigr)=0,
\]
all terms involving derivatives of $\mathcal M$ vanish. Hence
\[
 -\partial\bar\partial(I_{r'}-ff^H)_{Z_0}
       ((0,X),\overline{(0,Y)})
 =\mathcal M_{Z_0}\!\left(
   -\partial\bar\partial\rho_{Z_0}
       ((0,X),\overline{(0,Y)})\right).
\]
Since $f$ is holomorphic, we obtain from~\eqref{eq:source-Levi}
in the target that the left hand side is
\[
 L_{Z_0}(X)L_{Z_0}(Y)^H.
\]
By~\eqref{eq:source-Levi}, the right hand side is
$\mathcal M_{Z_0}(XY^H)$.
\end{proof}

\subsection{Orthogonal subspaces and the dimension estimate}\label{sec:estimates}

Suppose $s>r$. Following Kim and Zaitsev~\cite{KZ13}, we apply
\eqref{eq:Levi-natural} to matrices with only one nonzero column.

Let $e_1,\ldots,e_r$ be the standard basis of $\mathbb{C}^r$.
For $x\in\mathbb{C}^r$ and $1\le j\le s-r$, let $X_j(x)$ have
$x$ in column $j$ and zeros elsewhere. Set
\[
L_j(x):=L_{Z_0}(X_j(x)).
\]
Since
\[
X_i(x)X_j(y)^H=\delta_{ij}xy^H,
\]
it follows from Lemma~\ref{lem:Levi} that
\begin{equation}\label{eq:orthogonal-L}
	L_i(x)L_j(y)^H=\delta_{ij}\mathcal M_{Z_0}(xy^H).
\end{equation}
Let $E_{\alpha\beta}=e_\alpha e_\beta^H$ and consider the block matrix
\[
\mathcal G_{Z_0}
:=\bigl[\mathcal M_{Z_0}(E_{\alpha\beta})\bigr]_{\alpha,\beta=1}^r.
\]
By Choi's criterion~\cite{Choi}, we have $\mathcal G_{Z_0}\ge0$
if and only if $\mathcal M_{Z_0}(T)=\sum_{\mu=1}^g A_\mu T A_\mu^H$
for some $r'\times r$ matrices $A_\mu$. We recall the proof
to estimate the number of matrices $A_\mu$.

\begin{lemma}\label{lem:capacity}
	The matrix $\mathcal G_{Z_0}$ is positive semidefinite. Let
	$g(Z_0)=\rankop\mathcal G_{Z_0}$. Then there exist matrices
	$A_1,\ldots,A_{g(Z_0)}\in\C^{r'\times r}$ such that
	\begin{equation}\label{eq:matrix-factorization}
		\mathcal M_{Z_0}(T)=\sum_{\mu=1}^{g(Z_0)}A_\mu T A_\mu^H
		\qquad(T\in \C^{r\times r}).
	\end{equation}
	Moreover,
	\begin{equation}\label{eq:capacity}
		g(Z_0)(s-r)\leq s'-r'.
	\end{equation}
\end{lemma}

\begin{proof}
	For each $1\le j\le s-r$, we consider the block matrix
	\[
	\mathbf L_j=
	\begin{pmatrix}
		L_j(e_1)\\ \vdots\\ L_j(e_r)
	\end{pmatrix}
	\in \C^{rr'\times (s'-r')}.
	\]
	We can compute the $(\alpha,\beta)$ block of $\mathbf L_j\mathbf L_j^H$
	directly. It is $L_j(e_\alpha)L_j(e_\beta)^H=\mathcal M_{Z_0}(E_{\alpha\beta})$
	by~\eqref{eq:orthogonal-L}. Hence
	\[
	\mathcal G_{Z_0}=\mathbf L_j\mathbf L_j^H,
	\]
	so $\mathcal G_{Z_0}\ge0$ and the rank of each $\mathbf L_j$
	is $g(Z_0)$. We can now write
	\[
	\mathcal G_{Z_0}=\sum_{\mu=1}^{g(Z_0)}c_\mu c_\mu^H,
	\qquad
	c_\mu=
	\begin{pmatrix}a_{\mu1}\\ \vdots\\a_{\mu r}\end{pmatrix},
	\]
	where $a_{\mu\alpha}\in\C^{r'}$. If we denote by $A_\mu$ the
	$r'\times r$ matrix whose columns are $a_{\mu1},\ldots,a_{\mu r}$,
	then by comparing the $(\alpha,\beta)$ blocks we have
	\[
	\mathcal M_{Z_0}(E_{\alpha\beta})
	=\sum_{\mu=1}^{g(Z_0)}a_{\mu\alpha}a_{\mu\beta}^H
	=\sum_{\mu=1}^{g(Z_0)}A_\mu E_{\alpha\beta}A_\mu^H.
	\]
	As the $E_{\alpha\beta}$ form a basis of $\C^{r\times r}$,
	this proves~\eqref{eq:matrix-factorization} by linearity.

	We denote by $\mathcal E_j\subset\C^{s'-r'}$ the row space of
	$\mathbf L_j$. By~\eqref{eq:orthogonal-L},
	$\mathbf L_i\mathbf L_j^H=0$ for $i\ne j$. So the row spaces
	$\mathcal E_j$ are mutually orthogonal. Counting dimensions,
	we get
	\[
	(s-r)g(Z_0)=\sum_{j=1}^{s-r}\dim\mathcal{E}_j\leq s'-r',
	\]
	which proves \eqref{eq:capacity}.
\end{proof}

\subsection{Odd-order Type II}\label{sec:odd-levi}
By Clerc~\cite[Theorem~4.2]{Clerc}, the Shilov boundary of a
domain of Type~II is
\[
\mathcal S^{\mathrm{II}}_N
=\{Z\in\Skew_N(\C):ZZ^HZ=Z,\quad
\rankop Z=2\lfloor N/2\rfloor\}.
\]

Let $q=\lfloor N/2\rfloor$. By Youla's normal form~\cite{Youla},
for any $Z\in\Skew_N(\C)$ we can find $U\in U(N)$ and
$a_1,\ldots,a_q\ge0$ such that
\[
UZU^t=\operatorname{diag}(a_1J,\ldots,a_qJ,0_{N-2q}).
\]
If $Z$ is on the Shilov boundary, then from $ZZ^HZ=Z$ we
have $a_i^3=a_i$ for $1\le i\le q$. None of these numbers is
zero because $\rankop Z=2q$. So all $a_i=1$. Conversely,
if $a_1=\cdots=a_q=1$, both conditions hold. Hence
\[
\mathcal S^{\mathrm{II}}_N
=\left\{U\operatorname{diag}\bigl(J_{\lfloor N/2\rfloor},
0_{N-2\lfloor N/2\rfloor}\bigr)U^t:U\in U(N)\right\},
\]
where we omit the last block if $N$ is even. In this case
$\mathcal S^{\mathrm{II}}_N$ is just the set of skew-unitary
matrices. When $N=2n+1$, we have all the matrices $UE_nU^t$
with $U\in U(2n+1)$. For $W=UE_mU^t$, we have
$I-WW^H=U\diag(0_{2m},1)U^H$. So the form on $V_W$ has
nullity $2m$ and only one positive direction.

After a unitary congruence we can assume that the boundary
point is $E_n$. We write
\[
Z=\begin{pmatrix}A&b\\-b^t&0\end{pmatrix},\qquad
A\in\Skew_{2n}(\C),\quad b\in\C^{2n}.
\]
We write $j_nx=J_n\overline x$ for $x\in\C^{2n}$. Then
$j_n$ is antiunitary and $j_n^2=-I_{2n}$. Let
\[
\mathcal H_n=\{H=H^H:J_n\overline HJ_n^H=H\}.
\]
For $H=H^H$, we can rewrite $J_n\overline HJ_n^H=H$ as
$(HJ_n)^t=-HJ_n$. The complex vector space of matrices $T$
with $(TJ_n)^t=-TJ_n$ is closed under $T\mapsto T^H$.
If we write $T=(T+T^H)/2+i(T-T^H)/(2i)$, both Hermitian
parts belong to the same space. Hence this space is exactly
$\mathcal H_n\otimes_\R\C$. In particular,
$\dim_\R\mathcal H_n=\dim_\C\Skew_{2n}(\C)=n(2n-1)$.
For $H$ Hermitian and $B$ square we write
\[
\Pi_n(H)=\tfrac12(H+J_n\overline HJ_n^H),
\qquad \operatorname{Herm}(B)=\tfrac12(B+B^H).
\]
For matrices in the block form of $Z$, we denote by
$[\,\cdot\,]_{11}$ the upper left $2n\times2n$ block. Let
\[
\Phi_n(Z)=ZZ^HZ-Z,\qquad
\rho_n(Z)=-\Pi_n\!\left(\operatorname{Herm}\bigl([\Phi_n(Z)]_{11}J_n^H\bigr)\right).
\]
By definition, $\rho_n$ is a real analytic map into $\mathcal H_n$.
On $\mathcal S^{\mathrm{II}}_{2n+1}$ the equality $ZZ^HZ=Z$
implies $\rho_n(Z)=0$. Differentiating at $E_n$, we have
\begin{equation}\label{eq:normal-diff}
	d\rho_n(\dot A,\dot b)=-\dot A J_n^H-J_n\dot A^H\in\mathcal H_n.
\end{equation}
For any $H\in\mathcal H_n$, the matrix $\dot A=-HJ_n/2$ is
skew-symmetric and satisfies $d\rho_n(\dot A,0)=H$, from which
we see that $d\rho_n$ is surjective.

The stabilizer of $E_n$ in $U(2n+1)$ is
$\operatorname{Sp}(n)\times U(1)$. Using
$\dim_\R\operatorname{Sp}(n)=n(2n+1)$, we find that the orbit
of $E_n$ has real dimension $2n^2+3n$ and real codimension
$n(2n-1)$. The latter is precisely $\dim_\R\mathcal H_n$.
It follows from the implicit function theorem that $\rho_n=0$
defines $\mathcal S^{\mathrm{II}}_{2n+1}$ near $E_n$.

The real tangent space at $E_n$ is $\ker d\rho_n$.
By~\eqref{eq:normal-diff}, for a vector of type $(1,0)$ we have
$\partial\rho_n(\dot A,\dot b)=-\dot A J_n^H$. Thus the complex tangent
vectors are of the form $(0,\dot b)$ and we can identify the
complex tangent space with $\C^{2n}$.
To compute the Levi form, it suffices to set $A=J_n$. We then have
\[
[\Phi_n(Z)]_{11}=bb^HJ_n+J_n\overline b b^t,
\qquad
\rho_n(Z)=-bb^H-J_n\overline b b^tJ_n^H.
\]
Denote the Levi form $-\partial\bar\partial\rho_n$ at $E_n$
by $q_n$. Then for $x,y\in\C^{2n}$, we have
\begin{equation}\label{eq:levi}
	q_n(x,y)=xy^H+J_n\overline yx^tJ_n^H,
\end{equation}
with values in $\mathcal H_n\otimes_{\R}\C$. In particular, we have
\begin{equation}\label{eq:levi-zero}
	q_n(x,J_n\overline x)=0,\qquad
	\sum_{a=1}^{2n}q_n(e_a,e_a)=2I_{2n}.
\end{equation}

We may assume that $f(E_n)=E_m$. Denote by $L:\C^{2n}\to\C^{2m}$
the restriction of $df_{E_n}$ to the complex tangent space.
Since $\rho_n$ is a submersion at $E_n$, it follows from
Hadamard's lemma that we can write
\[
\rho_m(f(Z))=\mathcal M_Z(\rho_n(Z))
\]
where $\mathcal M_Z:\mathcal H_n\to\mathcal H_m$ is real linear
and depends real analytically on $Z$. Differentiating twice in
complex tangent directions at $E_n$ and complexifying
$\mathcal{M}:=\mathcal{M}_{E_n}$, we obtain
\begin{equation}\label{eq:naturality}
	q_m(Lx,Ly)=\mathcal M(q_n(x,y)).
\end{equation}
Indeed, each term involving a derivative of $\mathcal M_Z$
contains either $\rho_n(E_n)$ or a first derivative of $\rho_n$
at $E_n$ along a complex tangent vector. These are all zero as
in the proof of Lemma~\ref{lem:Levi}.

\begin{lemma}\label{lem:linear}
Suppose $L$ and $\mathcal M$ satisfy \eqref{eq:naturality}. Then
\[
 \mathcal M(I_{2n})=LL^H,\qquad \rankop\mathcal M(I_{2n})\leq2n.
\]
Also, $j_m$ leaves $\ker L^H\subset\C^{2m}$ invariant.
\end{lemma}
\begin{proof}
Let $B=J_m\overline L J_n$. Taking $y=J_n\overline x$ in
\eqref{eq:naturality}, we have by~\eqref{eq:levi-zero}
\[
 0=q_m(Lx,L(J_n\overline x))J_m
   =(Bx)(Lx)^t-(Lx)(Bx)^t,
\]
i.e., all the $2\times2$ minors of the matrix with columns $Lx$
and $Bx$ are zero. Thus $Lx,Bx$ are linearly dependent for all
$x\in\C^{2n}$.

Fix $x\in\ker L$. Subtracting the identity for $y$ from that for
$y+x$, we obtain $(Bx)(Ly)^t=(Ly)(Bx)^t$, so $Bx\in\C Ly$
whenever $Ly\ne0$.

Suppose first that $\rankop L\ge2$. Choose $y_1,y_2$ such that
$Ly_1$ and $Ly_2$ are linearly independent. Then $Bx=0$ for all
$x\in\ker L$. Thus $Lx\mapsto Bx$ defines an endomorphism of
$\operatorname{im}L$. Since every nonzero vector in this space
is an eigenvector, we have $B=\lambda L$ for some scalar $\lambda$.

When $\rankop L=1$, we have $Bx\in\operatorname{im}L$ for
$x\in\ker L$ by the preceding calculation. For $x\notin\ker L$,
the same inclusion follows from the linear dependence of $Lx$ and $Bx$. Hence
$j_m(\operatorname{im}L)=\operatorname{im}B=\operatorname{im}L$.
This is impossible since no complex line is invariant under $j_m$.
Indeed, if $j_mw=\mu w$, then $-w=j_m^2w=|\mu|^2w$.

For $L\ne0$, it follows from $L=J_m\overline B J_n=|\lambda|^2L$
that $|\lambda|=1$. For $L=0$, we take $\lambda=1$. In either case,
\[
 J_m\overline{LL^H}J_m^H=BB^H=|\lambda|^2LL^H=LL^H.
\]
Taking $x=y=e_a$ in \eqref{eq:naturality} and summing over $a$,
we obtain from \eqref{eq:levi-zero}
\[
 2\mathcal M(I_{2n})=LL^H+J_m\overline{LL^H}J_m^H=2LL^H,
\]
so $\mathcal M(I_{2n})=LL^H$ and its rank is at most $2n$.
Since $LL^H$ commutes with $j_m$, its kernel $\ker L^H$ is
invariant under $j_m$.
\end{proof}

\section{Analytic discs and the Hopf boundary lemma}\label{sec:local-analysis}

\subsection{Attached analytic discs}\label{sec:discs}

Let $\mathbb D$ be the unit disc in $\C$ and write
$\|A\|_F=(\operatorname{tr}(AA^H))^{1/2}$ for the Frobenius norm
of $A$. We use analytic discs attached to the Shilov boundary
in the sense of Bishop~\cite{Bishop}. Here $f$ is defined only
near one point of the Shilov boundary, so we need the whole
disc, including its boundary, to lie in this neighborhood.

\begin{lemma}\label{lem:discs}
	Suppose $s>r\geq1$. Let $\mathcal W$ be an open neighborhood of
	$Z_0\in\mathcal S^{\mathrm{I}}_{r,s}$ in $\C^{r\times s}$.
	There is an open neighborhood $\mathcal V\subset\mathcal W$ of
	$Z_0$ such that for any $Z\in\mathcal V\cap\mathcal D^{\mathrm{I}}_{r,s}$
	there is a polynomial map $\gamma_Z:\C\to\C^{r\times s}$ with
	\[
	\gamma_Z(0)=Z,\qquad
	\gamma_Z(\partial\mathbb D)\subset \mathcal S^{\mathrm{I}}_{r,s}\cap \mathcal W,\qquad
	\gamma_Z(\overline{\mathbb D})\subset \mathcal W.
	\]
\end{lemma}

\begin{proof}
	Fix $Z\in\mathcal D^{\mathrm{I}}_{r,s}$ and write its singular
	value decomposition as
	\[
	Z=P_Z(D,0_{r\times(s-r)})Q_Z,\qquad
	D=\operatorname{diag}(a_1,\ldots,a_r),
	\]
	where $P_Z\in U(r)$, $Q_Z\in U(s)$ and $0\leq a_i<1$ for all $i$.
	Put $b_i=\sqrt{1-a_i^2}$ and $m_i=r-i+1$. For
	$\zeta\in\C\setminus\{0\}$, define $R_i(\zeta)$ by replacing
	the $2\times 2$ principal submatrix of $I_{r+1}$ in rows and columns $i$ and
	$r+1$ by
	\[
	\begin{pmatrix}
		a_i&b_i\zeta^{m_i}\\
		-b_i\zeta^{-m_i}&a_i
	\end{pmatrix}.
	\]
	Let $T(\zeta)$ consist of the first $r$ rows of
	$R_1(\zeta)\cdots R_r(\zeta)$. For $|\zeta|=1$, each factor is
	unitary, so the rows of $T(\zeta)$ are orthonormal.

	The negative powers of $\zeta$ in the $R_i(\zeta)$ do not occur
	in $T(\zeta)$. In fact, we have
	\begin{equation}\label{eq:disc-formula}
		\begin{aligned}
			T_{ii}(\zeta)&=a_i,\\
			T_{ij}(\zeta)&=0 &&(1\leq j<i\leq r),\\
			T_{ij}(\zeta)&=-b_i b_j
			\left(\prod_{i<\ell<j}a_\ell\right)
			\zeta^{m_i-m_j} &&(1\leq i<j\leq r),\\
			T_{i,r+1}(\zeta)&=b_i
			\left(\prod_{i<\ell\leq r}a_\ell\right)
			\zeta^{m_i} &&(1\leq i\leq r).
		\end{aligned}
	\end{equation}
	To compute the $i$-th row, we may omit the first $i-1$ factors.
	The $i$-th row of $R_i$ has $a_i$ in column $i$,
	$b_i\zeta^{m_i}$ in the last column and zeros elsewhere.
	For $j>i$, right multiplication by $R_j$ leaves the first $j-1$
	entries unchanged. If the last entry is $c$, the new entries in
	column $j$ and the last column are $-b_j\zeta^{-m_j}c$ and $a_jc$,
	respectively. Taking $j=i+1,\ldots,r$ in turn, we get~\eqref{eq:disc-formula}.

	Since $m_i-m_j=j-i>0$ for $i<j$, the off-diagonal entries of
	$T(\zeta)$ are polynomials in $\zeta$ which vanish at $0$. Hence
	\[
	T(0)=(D,0_{r\times1})\qquad\text{and}\qquad
	T(\zeta)T(\zeta)^H=I_r\quad\text{for } |\zeta|=1.
	\]

	Since $s\ge r+1$, we can define
	\[
	\gamma_Z(\zeta)
	=P_Z\bigl(T(\zeta),0_{r\times(s-r-1)}\bigr)Q_Z.
	\]
	Then $\gamma_Z(0)=Z$ and $\gamma_Z(\zeta)\gamma_Z(\zeta)^H=I_r$
	for $|\zeta|=1$. By the unitary invariance of the Frobenius norm
	and~\eqref{eq:disc-formula}, for $|\zeta|\le1$ we get
	\begin{align*}
		\|\gamma_Z(\zeta)-Z\|_F^2
		&=\|T(\zeta)-(D,0_{r\times 1})\|_F^2\\
		&\leq\sum_{1\leq i<j\leq r}b_i^2b_j^2+\sum_{i=1}^r b_i^2
		\leq r\sum_{i=1}^r b_i^2
		=r\operatorname{tr}(I_r-ZZ^H).
	\end{align*}

	Choose $\varepsilon>0$ so that $B_F(Z_0,\varepsilon)\subset\mathcal W$.
	Since $Z_0Z_0^H=I_r$, we can take an open neighborhood
	$\mathcal V\subset\mathcal W$ of $Z_0$ on which
	\[
	\|Z-Z_0\|_F<\frac{\varepsilon}{2}\qquad\text{and}\qquad
	\operatorname{tr}(I_r-ZZ^H)<\frac{\varepsilon^2}{4r}.
	\]
	Thus for
	$Z\in\mathcal V\cap\mathcal D^{\mathrm I}_{r,s}$ and $|\zeta|\le1$,
	we have
	$\|\gamma_Z(\zeta)-Z_0\|_F\le\|\gamma_Z(\zeta)-Z\|_F+\|Z-Z_0\|_F<\varepsilon$,
	as desired.
\end{proof}

The estimate is independent of $P_Z$ and $Q_Z$, so we need not
choose them continuously in $Z$.

\begin{lemma}\label{lem:attached}
	Let $P\in\mathcal S^{\mathrm{II}}_{2n+1}$ and let $\mathcal W$ be
	an open neighborhood of $P$. Then there exists an open neighborhood
	$\mathcal V\subset\mathcal W$ of $P$ such that every
	$Z\in\mathcal V\cap\mathcal D^{\mathrm{II}}_{2n+1}$ is the center of
	a polynomial disc $\gamma_Z:\C\to\C^{(2n+1)\times(2n+1)}$ with
	\[
	\gamma_Z(0)=Z,\qquad
	\gamma_Z(\partial\mathbb D)\subset\mathcal S^{\mathrm{II}}_{2n+1}\cap\mathcal W,
	\qquad\gamma_Z(\overline{\mathbb D})\subset\mathcal W.
	\]
\end{lemma}

\begin{proof}
	Let $Z\in\mathcal D^{\mathrm{II}}_{2n+1}$. Applying Youla's normal
	form and permuting the coordinates, we can write $Z=U_Z C_D U_Z^t$,
	where $U_Z$ is unitary and
	\[
	C_D=\begin{pmatrix}0&(D,0_{n\times 1})\\-(D,0_{n\times 1})^t&0\end{pmatrix},\qquad
	D=\operatorname{diag}(a_1,\ldots,a_n),\quad 0\leq a_i<1.
	\]
	Let $T$ be the polynomial matrix in~\eqref{eq:disc-formula} with
	$r=n$. Then $T(0)=(D,0_{n\times 1})$, $T(\zeta)T(\zeta)^H=I_n$
	for $|\zeta|=1$, and
	\[
	\sup_{|\zeta|\leq1}\|T(\zeta)-(D,0_{n\times 1})\|_F^2
	\leq n\sum_{i=1}^n(1-a_i^2).
	\]
	Set
	\[
	\Gamma(\zeta)=\begin{pmatrix}0&T(\zeta)\\ -T(\zeta)^t&0\end{pmatrix}\qquad\text{and}\qquad
	\gamma_Z(\zeta)=U_Z\Gamma(\zeta)U_Z^t.
	\]
	For $|\zeta|=1$, we have $\Gamma\Gamma^H=\diag(I_n,T^t\overline T)$.
	Since $\overline T T^t=I_n$, the matrix $T^t\overline T$ is an
	orthogonal projection of rank $n$, so $2n$ singular values of
	$\Gamma$ are equal to one and the remaining one is zero.
	It follows that
	$\gamma_Z(\partial\mathbb D)\subset\mathcal S^{\mathrm{II}}_{2n+1}$.

	By our choice of $T$, we have $\gamma_Z(0)=Z$. Since the two
	off-diagonal blocks of $\Gamma(\zeta)-C_D$ have the same Frobenius
	norm, we get
	\[
	\sup_{|\zeta|\leq1}\|\gamma_Z(\zeta)-Z\|_F^2
	= 2\sup_{|\zeta|\leq1}\|T(\zeta)-(D,0_{n\times 1})\|_F^2
	\leq 2n\sum_{i=1}^n(1-a_i^2)
	= n\bigl(2n-\operatorname{tr}(ZZ^H)\bigr).
	\]
	Since $\operatorname{tr}(PP^H)=2n$, the right hand side tends to
	zero as $Z\to P$. Choosing $\varepsilon$ and $\mathcal V$ as in
	the proof of Lemma~\ref{lem:discs}, we obtain
	$\gamma_Z(\overline{\mathbb D})\subset\mathcal W$.
\end{proof}

\begin{proposition}\label{prop:contractive}
	Let $(D,S)$ be either $(\mathcal D^{\mathrm{I}}_{r,s},\mathcal S^{\mathrm{I}}_{r,s})$
	with $s>r\geq1$ or $(\mathcal D^{\mathrm{II}}_{2n+1},\mathcal S^{\mathrm{II}}_{2n+1})$
	with $n\geq1$. Let $P\in S$ and let $f:\mathcal U_c\to \C^{p\times q}$
	be a holomorphic map defined on an open neighborhood $\mathcal U_c$
	of $P$. If
	\[
		I_p-f(W)f(W)^H\geq0 \qquad\text{for all } W\in\mathcal U_c\cap S,
	\]
	then there exists an open neighborhood $\mathcal V\subset\mathcal U_c$
	of $P$ such that
	\begin{equation}\label{eq:contractive}
		I_p-f(Z)f(Z)^H\geq0\qquad\text{for all } Z\in\mathcal V\cap D.
	\end{equation}
\end{proposition}

\begin{proof}
	Take $\mathcal W=\mathcal U_c$ in Lemma~\ref{lem:discs} or
	Lemma~\ref{lem:attached}. For $Z\in\mathcal V\cap D$, let $\gamma_Z$
	be the corresponding disc. Fix $v\in\C^{1\times p}$. Since
	$\gamma_Z(\overline{\mathbb D})\subset\mathcal U_c$, the function
	$\zeta\mapsto\|vf(\gamma_Z(\zeta))\|^2$ is subharmonic on a
	neighborhood of $\overline{\mathbb D}$. For $|\zeta|=1$, we have
	$\gamma_Z(\zeta)\in\mathcal U_c\cap S$, so
	$\|vf(\gamma_Z(\zeta))\|^2\le\|v\|^2$. Applying the maximum
	principle at $\zeta=0$, we get $\|vf(Z)\|^2\le\|v\|^2$ for all $v$.
	This proves~\eqref{eq:contractive}.
\end{proof}

\subsection{The Hopf boundary lemma on a complex line}
\label{sec:Hopf}
\begin{lemma}\label{lem:hopf}
	Let $h:U\to\mathbb R$ be a $C^2$ function on an open neighborhood
	$U\subset\C$ of $1$. Suppose that $h$ is nonnegative and superharmonic
	on $U\cap\mathbb D$. If $h(1)=0$ and
	$\left.\frac{d}{dt}h(t)\right|_{t=1}=0$, then $h$ vanishes
	identically on some open disc $\Delta\subset U\cap\mathbb D$
	tangent to $\partial\mathbb D$ at $1$.
\end{lemma}

\begin{proof}
	Choose $0<a<1$ sufficiently small so that the disc
	$\Delta=\{\zeta:|\zeta-(1-a)|<a\}$ satisfies
	$\overline\Delta\subset U$. Then $\Delta\subset\mathbb D$ and
	$\partial\Delta$ is tangent to $\partial\mathbb D$ at $1$.
	If $h$ does not vanish identically on $\Delta$, its inward normal
	derivative at $1$ is positive by the Hopf boundary lemma. But
	this derivative is $-\left.\frac{d}{dt}h(t)\right|_{t=1}=0$.
\end{proof}

Suppose $\|vf(P)\|=1$ for a unit row vector $v$. To prove that
$vf$ is constant, it suffices to have $\|vf\|=1$ at one interior
point near $P$. For this we apply Lemma~\ref{lem:hopf} to the
restriction of $1-\|vf\|^2$ to the line $\zeta\mapsto\zeta P$.

\begin{lemma}\label{lem:fixed-row}
	Let $D$ be a domain in a finite-dimensional complex vector space and
	let $P\in\partial D$. Suppose that $\zeta P\in D$ for all
	$\zeta\in\mathbb D$ sufficiently close to $1$. Let
	$f:\mathcal U_c\to \C^{p\times q}$ be a holomorphic map on a
	connected open neighborhood $\mathcal U_c$ of $P$ such that
	\[
		I_p-f(Z)f(Z)^H\geq0 \qquad\text{on }\mathcal V\cap D
	\]
	for some open neighborhood $\mathcal V\subset\mathcal U_c$ of $P$.
	If $v\in\C^{1\times p}$ is a row vector satisfying
	\[
		\|vf(P)\|=\|v\|\qquad\text{and}\qquad
		\left.\frac{d}{dt}\bigl(\|v\|^2-\|vf(tP)\|^2\bigr)\right|_{t=1}=0,
	\]
	then $vf(Z)=vf(P)$ for all $Z\in\mathcal U_c$.
\end{lemma}

\begin{proof}
	The assertion is clear for $v=0$, so we may assume $\|v\|=1$.
	Put $h(\zeta)=1-\|vf(\zeta P)\|^2$ for $\zeta$ near $1$. Then
	$h$ is superharmonic. For $\zeta\in\mathbb D$ sufficiently close
	to $1$, we have $\zeta P\in\mathcal V\cap D$, so $h(\zeta)\ge0$.
	Since $h$ and its radial derivative vanish at $1$, it follows from
	Lemma~\ref{lem:hopf} that $h$ vanishes on a disc in $\mathbb D$
	tangent to $\partial\mathbb D$ at $1$.

	Choose $\zeta_*$ in this disc sufficiently close to $1$ so that
	$Z_*=\zeta_*P\in\mathcal V\cap D$. Write $c=vf(Z_*)$. Then
	$\|c\|=1$ since $h(\zeta_*)=0$. Let $\mathcal W$ be a connected
	neighborhood of $Z_*$ in $\mathcal V\cap D$. The holomorphic
	function $vf(Z)c^H$ takes the value $1$ at $Z_*$ and
	$|vf(Z)c^H|\le\|vf(Z)\|\le1$ on $\mathcal W$. Hence
	$vf(Z)c^H=1$ on $\mathcal W$ by the maximum modulus principle.
	It follows that
	\[
		\|vf(Z)-c\|^2 = \|vf(Z)\|^2 + \|c\|^2 - 2\operatorname{Re}\bigl(vf(Z)c^H\bigr) \leq 1 + 1 - 2 = 0,
	\]
	so $vf=c$ on $\mathcal W$. By the identity theorem $vf=c$
	on $\mathcal U_c$, where $c=vf(P)$.
\end{proof}
\newpage
\section{Maps between domains of the same type}\label{sec:proofs}

\subsection{Type I}
\begin{lemma}\label{lem:null-kernel}
	Let $Z_0\in\mathcal U_c\cap\mathcal S^{\mathrm{I}}_{r,s}$.
	Let $N_{Z_0}$ be the left kernel of $\mathcal M_{Z_0}(I_r)$
	and $K$ the graph of $v\mapsto vf(Z_0)$ on $N_{Z_0}$, i.e.,
	\[
	N_{Z_0}:=\bigl\{v\in\C^{1\times r'}:v\mathcal M_{Z_0}(I_r)=0\bigr\},
	\qquad
	K:=\bigl\{[\,v,vf(Z_0)\,]:v\in N_{Z_0}\bigr\}
	\subset\mathbb C^{r',s'}.
	\]
	Then $K$ is null in $\mathbb C^{r',s'}$ and
	\[
	\dim K=\dim N_{Z_0}
	=r'-\rankop\mathcal M_{Z_0}(I_r)
	\geq r'-g(Z_0)r.
	\]
\end{lemma}

\begin{proof}
	Let $v,w\in N_{Z_0}$. Since $f(Z_0)f(Z_0)^H=I_{r'}$, we have
	\[
	\big\langle[\,v,vf(Z_0)\,],
	[\,w,wf(Z_0)\,]\big\rangle_{r',s'}
	=vw^H-vf(Z_0)f(Z_0)^H w^H=0,
	\]
	so $K$ is null. The projection onto the first $r'$ coordinates
	maps $K$ isomorphically onto $N_{Z_0}$.

	Taking $I_r$ in~\eqref{eq:matrix-factorization} and noting that
	each $A_\mu$ has only $r$ columns, we get
	\[
	\rankop\mathcal M_{Z_0}(I_r)
	=\rankop\sum_{\mu=1}^{g(Z_0)}A_\mu A_\mu^H
	\leq\sum_{\mu=1}^{g(Z_0)}\rankop(A_\mu A_\mu^H)
	=\sum_{\mu=1}^{g(Z_0)}\rankop A_\mu
	\leq g(Z_0)r.
	\]
	It follows from the rank-nullity formula that
	\[
	\dim N_{Z_0}
	=r'-\rankop\mathcal M_{Z_0}(I_r)
	\geq r'-g(Z_0)r.
	\]
\end{proof}

Although we defined $K$ at $Z_0$, it is independent of the choice
of $Z_0$. This holds even without the inequalities in~\eqref{eq:gap}.

\begin{proposition}\label{prop:fixed-incidence}
	Let $F:\mathcal U\to G(r',r'+s')$ satisfy the boundary assumptions
	of Theorem~\ref{thm:main} and let $f$ be its local matrix
	representative. For the subspace $K$ defined at $Z_0$ in
	Lemma~\ref{lem:null-kernel}, we have
	\[
	K=\bigcap_{x\in\mathcal U}F(x).
	\]
\end{proposition}

\begin{proof}
	Fix a unit row vector $v\in N_{Z_0}$. Since
	$f(Z_0)f(Z_0)^H=I_{r'}$, we have $\|vf(Z_0)\|=1$. For real $t$
	near $1$, we have $I_r-(tZ_0)(tZ_0)^H=(1-t^2)I_r$. Taking
	$Z=tZ_0$ in~\eqref{eq:defining-factor} and multiplying on the
	left by $v$ and on the right by $v^H$, we get
	\[
	1-\|vf(tZ_0)\|^2
	=(1-t^2)v\mathcal M_{tZ_0}(I_r)v^H.
	\]
	Differentiating at $t=1$ and using $v\mathcal M_{Z_0}(I_r)=0$, we get
	\[
	\left.\frac{d}{dt}\bigl(1-\|vf(tZ_0)\|^2\bigr)\right|_{t=1}
	= -2v\mathcal M_{Z_0}(I_r)v^H = 0.
	\]
	Since $\zeta Z_0\in\mathcal D^{\mathrm I}_{r,s}$ for $|\zeta|<1$,
	we can apply Proposition~\ref{prop:contractive} and
	Lemma~\ref{lem:fixed-row} to get $vf(Z)=vf(Z_0)$ on $\mathcal U_c$.
	By linearity the equality holds for all $v\in N_{Z_0}$. Thus
	$[\,v,vf(Z_0)\,]=[\,v,vf(Z)\,]\in V_{f(Z)}$.

	Now $\{x\in\mathcal U:K\subset F(x)\}$ contains $\mathcal U_c$.
	It is a closed complex analytic subset of $\mathcal U$ since the
	$r'$-planes containing $K$ form a closed complex analytic subvariety
	of $G(r',r'+s')$. Hence $K\subset F(x)$ for all $x\in\mathcal U$
	by the connectedness of $\mathcal U$.

	Conversely, suppose that $[\,v,w\,]\in\bigcap_{x\in\mathcal U}F(x)$.
	Then $vf(Z)=w=vf(Z_0)$ on $\mathcal U_c$. Thus for real $t$ near
	$1$, we have $\|vf(tZ_0)\|^2=\|vf(Z_0)\|^2=\|v\|^2$.
	Differentiating $\|v\|^2-\|vf(tZ_0)\|^2$ at $t=1$ as above
	and using~\eqref{eq:matrix-factorization}, we get
	$0=v\mathcal M_{Z_0}(I_r)v^H=\sum_\mu\|vA_\mu\|^2$.
	Hence $vA_\mu=0$ for every $\mu$, so
	$v\mathcal M_{Z_0}(I_r)=\sum_\mu vA_\mu A_\mu^H=0$.
	This means that $v\in N_{Z_0}$ and $[\,v,w\,]\in K$.
\end{proof}

\begin{proof}[Proof of Theorem~\ref{thm:main}]
	Choose matrix coordinates so that $Z_0=(I_r,0)$ and
	$f(Z_0)=(I_{r'},0)$. By Lemma~\ref{lem:capacity} and \eqref{eq:gap},
	we have
	\[
	g(Z_0)(s-r)\le s'-r'<(k+1)(s-r),
	\]
	so $g(Z_0)\le k$. It follows from Lemma~\ref{lem:null-kernel}
	and Proposition~\ref{prop:fixed-incidence} that
	$\bigcap_{x\in\mathcal U}F(x)$ is a null subspace of $\C^{r',s'}$
	of dimension at least $r'-g(Z_0)r\ge r'-kr=d$. We can therefore
	choose a $d$-dimensional null subspace $K$ contained in $F(x)$
	for every $x\in\mathcal U$.

	Let $Z\in\mathcal D^{\mathrm I}_{r,s}$ be sufficiently close to
	$Z_0$. By Proposition~\ref{prop:contractive}, the matrix
	$I_{r'}-f(Z)f(Z)^H$ is positive semidefinite. For any
	$[\,v,vf(Z)\,]\in K$, we have $v(I_{r'}-f(Z)f(Z)^H)v^H=0$
	since $K$ is null. Hence $v(I_{r'}-f(Z)f(Z)^H)=0$. Multiplying
	on the right by $w^H$ for any $w\in\C^{1\times r'}$, we see that
	$[\,v,vf(Z)\,]$ is orthogonal to $[\,w,wf(Z)\,]$. Thus
	$V_{f(Z)}\subset K^\perp$. Since the planes contained in $K^\perp$
	form a closed complex subvariety of the Grassmannian, it follows
	by the identity theorem that $F(x)\subset K^\perp$ on $\mathcal U$.

	Since $f(Z_0)=(I_{r'},0)$, every vector in $K$ is of the form
	$[\,w,(w,0)\,]$. By constant unitary changes of the first $r'$
	and the last $s'$ coordinates of $\C^{r',s'}$, we can thus write
	\[
	K=\bigl\{[\,(v,0),(v,0)\,]:v\in\C^{1\times d}\bigr\}.
	\]
	For $Z\in\mathcal U_c$, it follows from $K\subset V_{f(Z)}$
	that $(v,0)f(Z)=(v,0)$ for every $v\in\C^{1\times d}$, i.e.,
	the first $d$ rows of $f(Z)$ are precisely $(I_d,0)$.
	On the other hand, $V_{f(Z)}\subset
	K^\perp$ implies that
	the first $d$ entries of each of the remaining rows vanish.
	Hence
	\[
	f(Z)=\operatorname{diag}\bigl(I_d,f_0(Z)\bigr)
	\]
	where $f_0:\mathcal U_c\to\C^{kr\times(kr+s'-r')}$ is holomorphic.
	Note that the change of coordinates at $Z_0$ in the source
	only affects the argument of $f_0$. For
	$Z\in\mathcal U_c\cap\mathcal S^{\mathrm I}_{r,s}$, by comparing
	the lower right blocks in $f(Z)f(Z)^H=I_{r'}$, we deduce that
	$f_0(Z)f_0(Z)^H=I_{kr}$, as asserted in~\eqref{eq:main-block}.

	The form $\langle\cdot,\cdot\rangle_{r',s'}$ induces a nondegenerate
	Hermitian form on $K^\perp/K$ of signature
	$(r'-d,s'-d)=(kr,kr+s'-r')$. The map $V\mapsto V/K$ identifies
	$\{V\in G(r',r'+s'): K\subset V\subset K^\perp\}$ with
	$G(kr,K^\perp/K)$. Thus $F_0(x)=F(x)/K$ defines a holomorphic
	map $F_0:\mathcal U\to G(kr,K^\perp/K)$.
\end{proof}

\begin{remark}
	We use the construction in \cite[Example~3.5]{GaoGap} for
	higher rank. Let $\delta=s-r$, $\delta'=s'-r'$, $d=r'-kr$
	and $\ell=\delta'-k\delta\in[0,\delta)$. We denote by
	$D_k(Z)=\diag(Z,\ldots,Z)$ the block diagonal matrix with $k$
	copies of $Z$ and put
	\[
	f_k(Z)=\begin{pmatrix}I_d&0&0\\0&D_k(Z)&0_{kr\times\ell}\end{pmatrix}.
	\]
	Let $v=(u,v_1,\ldots,v_k)$ with $u\in\C^{1\times d}$ and
	$v_i\in\C^{1\times r}$. Then $vf_k(Z)=(u,v_1Z,\ldots,v_kZ,0)$.
	If this row is constant on an open set, so is each of its
	blocks. By varying the entries of $Z$ one at a time, we see
	that $v_1=\cdots=v_k=0$. Conversely, if $v=(u,0,\ldots,0)$,
	then $vf_k(Z)=(u,0)$. Hence the dimension of the common null
	space is $d$. This proves the sharpness of the bound in
	Theorem~\ref{thm:main}.

	When $\delta'<\delta$, we will see that any holomorphic map
	$F:\mathcal U\to G(r',r'+s')$ satisfying
	$F(\mathcal U\cap\mathcal S^{\mathrm I}_{r,s})\subset
	\mathcal S^{\mathrm I}_{r',s'}$ is constant.
\end{remark}

\begin{corollary}
	Under the assumptions of Theorem~\ref{thm:main}, we have
	\[
	F(\mathcal U)\cap\mathcal D^{\mathrm{I}}_{r',s'}=\varnothing.
	\]
	In particular, under \eqref{eq:gap} no proper holomorphic map
	$\mathcal D^{\mathrm I}_{r,s}\to\mathcal D^{\mathrm I}_{r',s'}$
	extends holomorphically across a point of
	$\mathcal S^{\mathrm I}_{r,s}$ and maps a neighborhood of this
	point in $\mathcal S^{\mathrm I}_{r,s}$ into
	$\mathcal S^{\mathrm I}_{r',s'}$.
\end{corollary}

\begin{proof}
	We can take $0\ne v\in K$ because $\dim K=r'-kr>0$.
	For any $x\in\mathcal U$, the plane $F(x)$ contains the null
	vector $v$. So it cannot be positive.
\end{proof}

\begin{corollary}\label{cor:small}
	Suppose $s'-r'<s-r$. Then every $F$ satisfying the local
	holomorphic and boundary assumptions in Theorem~\ref{thm:main}
	is constant on $\mathcal U$.
\end{corollary}

\begin{proof}
	By Lemma~\ref{lem:capacity}, $g(Z_0)(s-r)\le s'-r'<s-r$,
	so $g(Z_0)=0$. Hence $\mathcal M_{Z_0}(I_r)=0$ and
	$N_{Z_0}=\C^{1\times r'}$. By Lemma~\ref{lem:null-kernel},
	the intersection in Proposition~\ref{prop:fixed-incidence}
	is itself an $r'$-plane. It is contained in the $r'$-plane
	$F(x)$ for each $x\in\mathcal U$, so the two planes coincide.
\end{proof}
\subsection{Odd-order Type II}
\begin{proof}[Proof of Theorem~\ref{thm:odd}]
	We may assume by unitary congruences that the given point is
	$E_n$ and $f(E_n)=E_m$. Let $a\in\C^{1\times2m}$ be a unit
	row vector such that $aL=0$. For $v=(a,0)$ we have
	$\|vf(E_n)\|=\|aJ_m\|=1$.

	By~\eqref{eq:normal-diff}, $\rho_m$ and the upper left
	$2m\times2m$ block of $I-WW^H$ have the same differential at
	$E_m$. Since the last entry of $v$ is zero,
	$1-\|vf(tE_n)\|^2$ and $a\rho_m(f(tE_n))a^H$ have the same
	derivative at $t=1$.
	For real $t$, we have $\rho_n(tE_n)=(t-t^3)I_{2n}$. Thus,
	differentiating $\rho_m(f(tE_n))=\mathcal M_{tE_n}(\rho_n(tE_n))$
	at $t=1$ and using Lemma~\ref{lem:linear}, we get
	\[
	\left.\frac{d}{dt}\bigl(1-\|vf(tE_n)\|^2\bigr)\right|_{t=1}
	=-2a\mathcal M(I_{2n})a^H=-2aLL^Ha^H=0.
	\]
	Since $\zeta E_n\in\mathcal D^{\mathrm{II}}_{2n+1}$ for $|\zeta|<1$,
	it follows from Proposition~\ref{prop:contractive} and
	Lemma~\ref{lem:fixed-row} that $vf(Z)=vf(E_n)=vE_m$ on the connected
	coordinate neighborhood $\mathcal U_c$.

	By Lemma~\ref{lem:linear}, $\ker L^H$ contains a $j_m$-invariant
	subspace of dimension $h=2(m-n)$. Choose an orthonormal basis of
	this subspace in pairs $u,j_mu$. For each basis vector $u$,
	we have $u^HL=0$, so the preceding equality holds for
	$v=(u^H,0)$. We can map this subspace onto the span of the first
	$h$ coordinate vectors by a matrix in
	$\operatorname{Sp}(m)=\{U\in U(2m):UJ_mU^t=J_m\}$. Since the
	corresponding unitary congruence fixes $E_m$, the first $h$ rows
	of $f(Z)$ in these coordinates coincide with those of $E_m$.
	By skew-symmetry, so do the first $h$ columns. Hence
	\[
	f(Z)=\operatorname{diag}\bigl(J_{m-n},g(Z)\bigr)
	\]
	where $g:\mathcal U_c\to\operatorname{Skew}_{2n+1}(\C)$ is holomorphic.
	Since $J_{m-n}$ is unitary and $f$ preserves the Shilov boundary,
	we have $g(\mathcal U_c\cap\mathcal S^{\mathrm{II}}_{2n+1})\subset\mathcal S^{\mathrm{II}}_{2n+1}$.
	This proves \eqref{eq:odd-block}.

	Recall from \cite[Section~2.2]{KMS} that $X_N\subset G(N,2N)$ is
	the connected component containing $V_0$ in the space of maximal
	isotropic subspaces for the complex symmetric bilinear form
	\[
	\beta_N\bigl((x,y),(x',y')\bigr)=x(y')^t+y(x')^t.
	\]
	For any subspace $K\subset\C^{2m+1,2m+1}$ we denote by
	$K^{\perp_\beta}$ and $K^\perp$ its orthogonal complements
	with respect to $\beta_{2m+1}$ and
	$h_{2m+1}=\langle\cdot,\cdot\rangle_{2m+1,2m+1}$, respectively.
	In our coordinates the $h$-dimensional subspace
	\[
	K=\bigl\{\bigl[(u,0),(uJ_{m-n},0)\bigr]:u\in\C^{1\times h}\bigr\}\subset\C^{2m+1,2m+1}
	\]
	is isotropic with respect to both $\beta_{2m+1}$ and $h_{2m+1}$.
	In fact, let $[(x,x'),(y,y')]$ be a vector with $x,y\in\C^{1\times h}$.
	It is orthogonal to $K$ with respect to $\beta_{2m+1}$ if and only
	if $y-xJ_{m-n}=0$. For $h_{2m+1}$ the condition is $x+yJ_{m-n}=0$.
	These two equations are equivalent because $J_{m-n}^2=-I_h$.
	So $K^{\perp_\beta}=K^\perp$.

	From the expression of $f$ we see that $K\subset V_{f(Z)}$ on
	$\mathcal U_c$. It follows from the identity theorem that
	$K\subset F(x)$ for all $x\in\mathcal U$. Since $F(x)$ is
	isotropic with respect to $\beta_{2m+1}$, we have
	$K\subset F(x)\subset K^{\perp_\beta}=K^\perp$ on $\mathcal U$.

	Using the projection onto the last coordinates $(x',y')$ in
	the two factors, we can identify the induced forms on $K^\perp/K$
	with $\beta_{2n+1}$ and $h_{2n+1}$, respectively.
	In an even-dimensional orthogonal space, two maximal isotropic
	subspaces lie in the same connected component if and only if
	their intersection has even codimension in either subspace \cite{PT}.
	Suppose that both subspaces contain $K$. If we take the
	quotient by $K$, the dimensions of the two subspaces and of
	their intersection decrease by $h$. Hence the codimension
	does not change. As $V_{E_m}/K=V_{E_n}$, the map
	$V\mapsto V/K$ induces a biholomorphism
	$\{V\in X_{2m+1}: K\subset V\subset K^\perp\}\simeq X_{2n+1}$.
	Thus $F_0(x)=F(x)/K$ defines a holomorphic map $F_0:\mathcal U\to X_{2n+1}$.
\end{proof}

\begin{remark}
	To see that the block size in Theorem~\ref{thm:odd} is sharp,
	define $f_0:\Skew_{2n+1}(\C)\to\Skew_{2m+1}(\C)$ by
	$f_0(Z)=\operatorname{diag}(J_{m-n},Z)$. Then $f_0$ maps
	$\mathcal S^{\mathrm{II}}_{2n+1}$ into $\mathcal S^{\mathrm{II}}_{2m+1}$.
	Let $a\in\C^{1\times(2n+1)}$ and suppose that $aZ$ is constant
	on a nonempty open set in $\Skew_{2n+1}(\C)$. For each $i$, choose $j\ne i$ and vary
	$Z_{ij}=-Z_{ji}$ with all other entries fixed. Since the $j$-th
	entry of $aZ$ is constant, we have $a_i=0$. Thus no nonzero
	linear combination of the rows of $Z$ is constant on this set.
	It follows that $\bigcap_{Z\in\mathcal U_c}V_{f_0(Z)}$ has
	dimension $2(m-n)$.
\end{remark}

\section{Maps between domains of different types}\label{sec:mixed}

\subsection{The Levi estimates}
Let $P$ be the point on the Shilov boundary at which $f$ is
defined. We may take $P$ and $f(P)$ to be $(I,0)$ or $E_\ell$
according as the domain in question is of Type~I or of Type~II
of odd order. We denote by $L$ the restriction of $df_P$ to the
complex tangent space and by $\mathcal M$ the complexification
of the map induced by $df_P$ on the normal spaces.
We use the defining functions in Sections~\ref{sec:Levi}
and~\ref{sec:odd-levi} according to the type of each domain.
The components of the defining function of the source form
part of a system of local real analytic coordinates because
this function is a submersion. When these components are
zero, the pullback of each component of the target defining
function is also zero. So by Hadamard's lemma we can write
each pullback as a linear combination of the source components
with real analytic coefficients, as in~\eqref{eq:defining-factor}.
Now we differentiate twice in complex tangent directions.
As in the proof of Lemma~\ref{lem:Levi}, we have
\begin{equation}\label{eq:mixed-levi}
 \mathcal L'(Lx,Ly)=\mathcal M(\mathcal L(x,y)),
\end{equation}
where $\mathcal L,\mathcal L'$ are the complexified Levi forms
at $P,f(P)$, respectively. We use $XY^H$ for Type~I and
$q_\ell(x,y)$ for Type~II of odd order. Recall that
$j_\ell x=J_\ell\overline x$ and put $Q_\ell(x)=q_\ell(x,x)$.

\subsubsection{From Type I to Type II of odd order}
Let $a=s-r$. As in Section~\ref{sec:estimates}, we consider one
column at a time. For $1\le i\le a$, define $L_i:\C^r\to\C^{2m}$
by $L_ix=L(xe_i^t)$. By~\eqref{eq:mixed-levi}, we have
\[
 q_m(L_i x,L_j y)=\delta_{ij}\mathcal M(xy^H)\qquad(x,y\in\C^r).
\]
For $u\ne0$, the off-diagonal entries of
\[
 q_m(u,v)J_m=(j_m v)u^t-u(j_m v)^t
\]
are, up to sign, the minors of order two of $[u,\ j_m v]$.
As the diagonal entries are zero, $q_m(u,v)=0$ if and only
if the two columns are linearly dependent, i.e., $v\in\C j_m u$.

If some $L_i=0$, then $Q_m(L_jx)=\mathcal M(xx^H)=0$ for all
$j,x$. Since $\operatorname{tr}Q_m(u)=2\|u\|^2$, we have $L=0$
and $\mathcal M(I_r)=0$. Suppose now that all the $L_i$ are
nonzero and write $U_i=\operatorname{im}L_i$. For $i\ne j$,
\[
  U_j\subset\C j_m u\quad\text{for every }0\ne u\in U_i.
\]
Thus, if $a\ge2$, each $U_i$ is a line and $U_j=j_mU_i$ for
$i\ne j$. If $a\ge3$, we would have $U_2=U_3=j_mU_1$
and $U_3=j_mU_2$. This is impossible since $j_m u=\lambda u$
implies $-u=|\lambda|^2u$ and hence the vector must be zero.
So in this case $L=0$.

Finally,
\[
 \mathcal M(I_r)=\sum_{\nu=1}^r Q_m(L_1e_\nu),\qquad
 \operatorname{im}\mathcal M(I_r)\subset U_1+j_mU_1.
\]
When $a=1$, we have $\dim U_1\le r$, while for $a=2$ we have
$\dim U_1\le1$. Hence the rank of $\mathcal M(I_r)$ is at most
$2r$, $2$ and $0$ for $a=1$, $a=2$ and $a\ge3$, respectively.

\subsubsection{From Type II of odd order to Type I}
We write $A(x)=Lx$. Here $A(x)$ is a $p\times b$ matrix since the target is
$\mathcal D^{\mathrm I}_{p,p+b}$. For simplicity, let $j=j_n$.
Since $q_n(x,jx)=0$ and $q_n(jx,jx)=q_n(x,x)$, we see
from~\eqref{eq:mixed-levi} that
\begin{equation}\label{eq:mixed-pair}
 A(x)A(jx)^H=0,\qquad A(x)A(x)^H=A(jx)A(jx)^H.
\end{equation}
We have $\ker BB^H=\ker B^H$ and hence
$\operatorname{im}BB^H=\operatorname{im}B$ for any matrix $B$.
Hence, from the second equality we see that $A(x)$ and $A(jx)$
have the same column space. By the first equality their row
spaces are orthogonal.

\begin{lemma}\label{lem:mixed-pencil}
Let $A,B$ belong to a complex linear space $\mathcal A$ of
rectangular matrices. If $A$ has maximal rank in $\mathcal A$,
then $B(\ker A)\subset\operatorname{im} A$.
\end{lemma}
\begin{proof}
Let $q=\rankop A$. By choosing bases in the two spaces we may
assume that $A_{ii}=1$ for $1\le i\le q$ and all the other
entries of $A$ are zero. For $i>q$ and $j>q$, we expand the
minor of $A+tB$ with rows $1,\ldots,q,i$ and columns
$1,\ldots,q,j$ along its last row. We have
\[
 0=t B_{ij}+O(t^2),
\]
since $\rankop(A+tB)\le q$. Thus $B_{ij}=0$ for all $i,j>q$
by comparison of coefficients, i.e.,
$B(\ker A)\subset\operatorname{im}A$.
\end{proof}

We now choose $x$ for which $q=\rankop A(x)$ is maximal and
write $U=\operatorname{im}A(x)$. By~\eqref{eq:mixed-pair},
$\operatorname{im}A(jx)=U$ and
$(\ker A(x))^\perp\perp(\ker A(jx))^\perp$. Hence
\[
 2q\le b,\qquad \ker A(x)+\ker A(jx)=\C^b.
\]
For any $y\in\C^{2n}$ we can apply Lemma~\ref{lem:mixed-pencil}
first to $A(x),A(y)$ and then to $A(jx),A(y)$, since in each
pair the first matrix has maximal rank. Thus
\[
 A(y)\C^b=A(y)(\ker A(x))+A(y)(\ker A(jx))\subset U.
\]
Let $B=[A(e_1),\ldots,A(e_{2n})]$. Taking $y=e_\nu$ above,
we see that all columns of $B$ lie in $U$. Conversely, since
$A(x)=\sum_\nu x_\nu A(e_\nu)$, we have
$U=\operatorname{im}A(x)\subset\operatorname{im}B$.
Thus $\operatorname{im}B=U$ and
\[
 BB^H=\sum_{\nu=1}^{2n}\mathcal M(q_n(e_\nu,e_\nu))
     =\mathcal M(I_{2n}+J_nJ_n^H)=2\mathcal M(I_{2n}),
\]
from which it follows that
\[
 \rankop\mathcal M(I_{2n})=\rankop BB^H=\rankop B=q
 \le\min\{p,\lfloor b/2\rfloor\}.
\]

\subsection{The constant blocks}
Let $R(t)=I-f(tP)f(tP)^H$. We take $R_0=R$ if the target is
of Type~I. If it is of Type~II of odd order, we take $R_0$ to
be the leading principal submatrix of order $2m$ of $R$.
Along $tP$ the derivative of the defining matrix of the source
at $t=1$ is $-2I$. As in Section~\ref{sec:proofs}, for any row
vector $v$ with $v^H\in\ker\mathcal M(I)$, we have
\[
 R_0(1)=0,\qquad R_0'(1)=-2\mathcal M(I),\qquad vR_0'(1)v^H=0.
\]
For Type~II we have used~\eqref{eq:normal-diff}. In this case
we add a zero at the end of $v$. In either case,
\[
 \|vf(P)\|=\|v\|,\qquad
 \left.\frac{d}{dt}\bigl(\|v\|^2-\|vf(tP)\|^2\bigr)\right|_{t=1}=0.
\]
Since $\zeta P$ is in the domain for $|\zeta|<1$, we can apply
Proposition~\ref{prop:contractive} and Lemma~\ref{lem:fixed-row}
to conclude that $vf(Z)$ is constant near $P$.

For a target of Type~I, we can choose $p-k$ orthonormal
vectors in $\ker\mathcal M(I_{2n})$. After unitary changes
of bases we may assume that the first $p-k$ rows of $f$ are
those of $(I_p,0)$. We claim that the corresponding columns
are also constant. Indeed, at an interior point let
$C=I_p-ff^H$. For $i\le p-k$ and $j\ne i$, we have $C_{ii}=0$
and $C_{ji}=-f_{ji}$. Since $C\ge0$,
\[
 |f_{ji}|^2=|C_{ji}|^2\le C_{jj}C_{ii}=0.
\]
Our claim now follows in a neighborhood of $P$ by the identity
theorem.

If the target is of Type~II of odd order, the dimension of
$\ker\mathcal M(I_r)$ is at least $2(m-k)$. Moreover, this
kernel is invariant under $j_m$. As in the proof of
Theorem~\ref{thm:odd}, we can choose $m-k$ orthonormal pairs
$u,j_m u$ in the kernel and, by a unitary symplectic congruence,
assume that the first $2(m-k)$ rows of $f$ are $(J_{m-k},0)$.
In this case the assertion for the columns follows immediately
from skew-symmetry.
Thus in the two cases we have, respectively,
\[
 f(Z)=\diag(I_{p-k},g(Z)),\qquad
 f(Z)=\diag(J_{m-k},g(Z)),
\]
where $g$ preserves the Shilov boundary.

\subsection{Sharpness}
\begin{lemma}\label{lem:mixed-charts}
Put $\Imm W=(W-W^H)/(2i)$. Near a point of the Shilov boundary
there are local holomorphic coordinates $(W,X)$ for Type~I and
$(W,x)$ for Type~II of odd order in which the matrices
\[
  \Imm W-XX^H,\qquad
  \Imm W-Q_n(x),
\]
respectively, are positive definite precisely in the domain
and vanish precisely on its Shilov boundary. Here
$W\in\C^{r\times r}$ and $X\in\C^{r\times a}$ for Type~I,
and $W\in\mathcal H_n\otimes_{\R}\C$ and $x\in\C^{2n}$
for Type~II of odd order.
\end{lemma}

\begin{proof}
For Type~I, if $Z=(A,B)$ is near $(I_r,0)$, we let
\[
 W=i(I_r-A)(I_r+A)^{-1},\qquad X=(I_r+A)^{-1}B.
\]
Then $A=(iI_r+W)^{-1}(iI_r-W)$, $B=(I_r+A)X$ and
\[
 \Imm W-XX^H=(I_r+A)^{-1}(I_r-AA^H-BB^H)(I_r+A^H)^{-1}.
\]

For Type~II, we write $(v,t)=Z(u,s)$, where $u,v\in\C^{2n}$
are column vectors and $s,t\in\C$. The skew-symmetry of $Z$
means that $u^tv+st=0$ for all such vectors. Let
\[
 p=\tfrac12(u+J_n^Hv),\qquad q=\tfrac12(u-J_n^Hv).
\]
For $Z=E_n$, the linear map $(u,s)\mapsto(p,s)$ is the identity
and hence it remains invertible near $E_n$. We can therefore
write $q=Bp+cs$. Since $u=p+q$ and $v=J_n(p-q)$, we have
\[
 0=u^tv+st=-2p^tJ_nBp-2sp^tJ_nc+st.
\]
By taking $s=0$ we see that $J_nB$ is skew-symmetric, i.e.,
$B^tJ_n=J_nB$. Cancelling the common factor in the remaining
terms, we have $t=2(J_nc)^tp$ identically.

We take $W=iB\in\mathcal H_n\otimes_\R\C$ and $x=c$ as our
coordinates. In fact, given $W,x$ near $0$, let $B=-iW$ and
$c=x$. We can solve for $p,v,t$ successively as follows.
\[
 p=(I_{2n}+B)^{-1}(u-cs),\qquad
 v=J_n(p-Bp-cs),\qquad t=2(J_nc)^tp.
\]
Thus $Z$ depends holomorphically on the coordinates. We have
$u^tv+st=0$ for all $u,s$ by substitution, so $Z^t=-Z$.

Since $\|u\|^2-\|v\|^2=4\Ree(p^Hq)$ and
$|t|^2=4|(j_nc)^Hp|^2$, we can complete the square in $s$
and write
\[
 \|u\|^2+|s|^2-\|v\|^2-|t|^2
 =|s+2c^Hp|^2+
 4p^H\bigl((B+B^H)/2-cc^H-(j_nc)(j_nc)^H\bigr)p.
\]
In the variables $(s+2c^Hp,p)$ the matrix of this form is
$\diag(1,4(\Imm W-Q_n(x)))$. Thus the form is positive definite
if and only if $\Imm W>Q_n(x)$, and positive semidefinite of
rank one if and only if $\Imm W=Q_n(x)$.
\end{proof}

For the sharpness of Theorem~\ref{thm:mixed}, if $k=0$, any
constant map into the Shilov boundary will do. We may thus
assume $k>0$. We construct $g$ in the two cases separately.

\begin{itemize}
\item $\mathcal D^{\mathrm I}_{r,r+a}\to\mathcal D^{\mathrm{II}}_{2k+1}$.
Suppose first that $a=1$. We write $W_k=(W_{ij})_{1\le i,j\le k}$
and denote by $X_k$ the first $k$ rows of $X$. Then
\[
 \Imm W_k-X_kX_k^H
 =\bigl((\Imm W-XX^H)_{ij}\bigr)_{1\le i,j\le k}.
\]
Let $T$ be the $k\times(k+1)$ matrix corresponding to $(W_k,X_k)$
in bounded coordinates. As in the proof of Lemma~\ref{lem:attached},
we take
\[
 g=\begin{pmatrix}0&T\\-T^t&0\end{pmatrix},\qquad
 gg^H=\diag(TT^H,T^t\overline T).
\]
At interior points $\|g\|_{\mathrm{op}}=\|T\|_{\mathrm{op}}<1$.
On the Shilov boundary $TT^H=I_k$, so $gg^H$ is an orthogonal
projection of rank $2k$.

For $a=2$, we have $k=1$. If we let $w=W_{11}$ and
$z=(X_{11},X_{12})$, then $(\Imm W-XX^H)_{11}=\Imm w-\|z\|^2$.
Hence $(w,z)$ belongs to the Siegel realization of $\mathbb B^3$
at interior points and to its boundary at Shilov boundary
points. Recall that in bounded coordinates $\mathbb B^3$ can
be identified with $\mathcal D^{\mathrm{II}}_3$ by means of
the three entries above the diagonal.

\item $\mathcal D^{\mathrm{II}}_{2n+1}\to\mathcal D^{\mathrm I}_{k,k+b}$.
We only need the first pair of coordinates for $j_n$, for which
\[
 \bigl((\Imm W-Q_n(x))_{ij}\bigr)_{1\le i,j\le2}
 =(\Imm W_{11}-|x_1|^2-|x_2|^2)I_2.
\]
We denote by $z\in\C^{1\times3}$ the ball coordinate corresponding
to $(W_{11},x_1,x_2)$. Following~\cite[Example~3.5]{GaoGap},
we take
\[
 g=(\diag(\underbrace{z,\ldots,z}_{k}),0),\qquad
 gg^H=\|z\|^2 I_k,
\]
where the last $b-2k$ columns are zero.
\end{itemize}

In each case we see that $g$ preserves the Shilov boundary
and maps nearby interior points into the smaller domain.
In bounded coordinates we now define $f=\iota\circ g$, where
\[
 \iota(Y)=\diag(I_{p-k},Y)\quad\text{or}\quad
 \iota(Y)=\diag(J_{m-k},Y)
\]
for a target of Type~I or Type~II, respectively.

For any interior point $Z_0$ sufficiently close to $P$, let
$Y_0=g(Z_0)$. Since $I-Y_0Y_0^H>0$, the nullity of
$I-f(Z_0)f(Z_0)^H$ is $p-k$ or $2(m-k)$, respectively.

Let $\sigma$ be an automorphism of the target. We claim that
the unitary block cannot be made larger by composing with
this automorphism. By Kaup~\cite[p.~250, (iii)]{Kaup02},
$\sigma$ extends to a biholomorphic automorphism of the
compact dual and hence preserves the closure of the domain.
For $Y$ in a ball about $Y_0$ in the smaller domain, we write
$H=\sigma\circ\iota$. Its image is in the closure of the
target. Since $d\iota$ is injective and $d\sigma$ is
nonsingular, we have
\[
 \|H(Y)\|_{\mathrm{op}}\le1,\qquad
 \rankop dH_{Y_0}=
 \begin{cases}
 k(k+b)&\text{for Type~I},\\
 k(2k+1)&\text{for Type~II}.
 \end{cases}
\]
Suppose $H(Y_0)$ has a unitary block of size $p-l$ or $2(m-l)$,
where $0\le l<k$. Let $r(Y)$ be any row meeting this block.
The function $r(Y)r(Y_0)^H$ has modulus at most one and takes
the value one at $Y_0$. By the maximum modulus principle,
\[
 r(Y)r(Y_0)^H=1,\qquad
 \|r(Y)-r(Y_0)\|^2=\|r(Y)\|^2-1\le0.
\]
Hence $r(Y)=r(Y_0)$. Applying the same argument to the
columns, we see that $dH_{Y_0}$ can have nonzero entries only
in the remaining block. This block belongs to
$\C^{l\times(l+b)}$ or $\Skew_{2l+1}(\C)$. Comparing dimensions,
we get
\[
 \begin{array}{ll}
 k(k+b)\le l(l+b)<k(k+b) &\text{for Type~I},\\
 k(2k+1)\le \binom{2l+1}{2}<k(2k+1) &\text{for Type~II},
 \end{array}
\]
a contradiction in either case.

\section{Domains of tube type}\label{sec:tube}
Among the classical domains, those of tube type are
$\mathcal D^{\mathrm I}_{n,n}$, $\mathcal D^{\mathrm{II}}_{2n}$
and the domains of Types~III and~IV
\cite[Section~9]{Clerc}.

\begin{proof}[Proof of Theorem~\ref{thm:mixed-tube}]
We use the Cayley transform to write a domain of tube type
as $V+i\Omega$ in $V\otimes_\R\C$, where $\Omega$ is an open
symmetric cone in $V$. The piece of the Shilov boundary under
consideration is then contained in $V$
\cite[Appendix~A and Section~IV]{CN}.

We first consider the case where $D'$ is of tube type and $D$
is not. Let $X,Y$ be real CR tangent fields on the Shilov
boundary of $D$. As the Shilov boundary of $D'$ is totally real,
\[
 Xf=Yf=0,\qquad [X,Y]f=X(Yf)-Y(Xf)=0.
\]
For Type~I, if we take a matrix with first column $x$ and all
other columns zero, we see from~\eqref{eq:source-Levi} that
the value of the Levi form on the diagonal is $xx^H$.
For Type~II of odd order we have, by~\eqref{eq:levi},
\[
 q_n(x,x)=xx^H+(j_nx)(j_nx)^H=2\Pi_n(xx^H).
\]
The matrices $xx^H$ span the real vector space of Hermitian
matrices and $\Pi_n$ maps $\Herm_{2n}$ onto $\mathcal H_n$.
Thus in either case the CR tangent fields and their brackets
span the tangent space of the Shilov boundary. Hence $f$ is
constant on the Shilov boundary near $p$ and, by genericity,
in a neighborhood of $p$.

Suppose now that $D$ is of tube type. We may assume $p=0$.
Let $\ell$ be a real linear functional in the interior of the
dual cone of $\Omega$. We use the same notation for its
complex linear extension. Then
\[
 \ell(V)=\R,\qquad \ell(x+iy)=\ell(x)+i\ell(y)\in\mathbb H
 \quad(x\in V,\ y\in\Omega),
\]
where $\mathbb H$ is the upper half-plane.
Let $X'\subset\mathbb P^N$ be the compact dual of $D'$ in its
standard nondegenerate embedding and $S'$ the Shilov boundary
of $D'$. We will construct a map of the form $f(z)=\gamma(\ell(z))$.
Note that for any $e\in V$ with $\ell(e)=1$ we have
$f(te)=\gamma(t)$. Hence it suffices to construct a holomorphic
curve $\gamma$ in $X'$ near $0$ which takes the real axis into
$S'$ and the upper half-plane into $D'$ and whose image is
not contained in any hyperplane.

We may assume that $p'\in S'$ is the origin in the coordinates
of Lemma~\ref{lem:mixed-charts} or in tube coordinates.
Let $d=\dim_\R S'$ and $\psi\colon(\R^d,0)\to(S',p')$ be
a real analytic parametrization. Its holomorphic extension
to a neighborhood $U$ of $0$ in $\C^d$ will also be denoted
by $\psi$. Shrinking $U$ if necessary, we can assume that
$\psi(w)=[1:\psi_1(w):\cdots:\psi_N(w)]$ in an affine chart
and we let $\Psi(w)=(1,\psi_1(w),\ldots,\psi_N(w))$.

We claim that for any sufficiently small $\rho>0$, we can
find $w_1,\ldots,w_{N+1}\in\R^d$ such that
\[
 \|w_j\|\le\rho^2,\qquad
 \det\begin{pmatrix}\Psi(w_1)\\ \vdots\\ \Psi(w_{N+1})\end{pmatrix}\ne0.
\]
In fact, if the rows obtained from all the points of the real
ball did not span the whole space, there would be a nonzero
column $c\in\C^{N+1}$ such that $\Psi(w)c=0$ for every real
$w$ with $\|w\|<\rho^2$. Hence an open piece of $S'$ would
lie in a hyperplane. By genericity the same hyperplane would
contain $X'$, which is impossible.

We can choose $v_0\in\R^d$ such that
\[
 d\psi_0(v_0)=
 \begin{cases}
 (I,0)&\text{if }D'\text{ is not of tube type},\\
 y'\in\Omega'&\text{if }D'\text{ is of tube type}.
 \end{cases}
\]
Here $\Omega'$ is the open cone corresponding to $D'$ in the
second case. In the first case we can make this choice since
the tangent space at $0$ is defined by $\Imm W=0$.

Let $\tau_1,\ldots,\tau_{N+1}\in(-1,1)$ be distinct and nonzero.
We want a polynomial $P_\rho$ of degree at most $N+2$ with
coefficients in $\R^d$ such that
\[
 P_\rho(0)=0,\qquad P_\rho'(0)=v_0,\qquad P_\rho(\rho\tau_j)=w_j\quad (1\le j\le N+1).
\]
Any two such polynomials agree. In fact, their difference
vanishes to order at least two at the origin and vanishes
at the other nodes. It is thus divisible by
$t^2\prod_j(t-\rho\tau_j)$, a polynomial of degree $N+3$.
Let
\[
 L(s)=\prod_{j=1}^{N+1}\left(1-\frac{s}{\tau_j}\right),\qquad
 L_j(s)=\prod_{i\ne j}\frac{s-\tau_i}{\tau_j-\tau_i}.
\]
Using the Lagrange polynomials $L_j$, we take
\[
 P_\rho(\rho s)=\rho s L(s)v_0+
 \sum_{j=1}^{N+1}\frac{s^2}{\tau_j^2}L_j(s)w_j.
\]
In fact, $L(0)=1$ and every term in the sum vanishes to order
at least two at the origin. For the other nodes we have
$L(\tau_i)=0$ and $L_j(\tau_i)=\delta_{ij}$. Since
$\|w_j\|\le\rho^2$, for $0<\rho<1$ we get
\[
 \max_{|t|\le\rho}\|P_\rho(t)\|
 \le\rho\|v_0\|\max_{|s|\le1}|L(s)|
    +\rho^2\sum_{j=1}^{N+1}\frac{\max_{|s|\le1}|L_j(s)|}{\tau_j^2}
 \le C\rho,
\]
where $C$ depends only on the fixed nodes and the prescribed
derivative. In particular, it is independent of $\rho$ and
the $w_j$.

Write $\Delta_\rho=\{t:|t|<\rho\}$. For $\rho$ sufficiently
small we have $P_\rho(\Delta_\rho)\subset U$ and we can define
$\gamma=\psi\circ P_\rho$. If $a$ is real and $|a|<\rho$, then
$P_\rho(a)$ is real by the choice of the coefficients and
hence $\gamma(a)\in S'$.

For a target not of tube type let $h$ be the defining matrix
in Lemma~\ref{lem:mixed-charts}. For a target of tube type take
the imaginary part in tube coordinates. In either case we have
$h(\gamma(a))=0$. Integrating along the vertical segment
from $a$ to $a+ib$, we obtain
\[
 h(\gamma(a+ib))=b\int_0^1
 dh_{\gamma(a+itb)}\bigl(i\gamma'(a+itb)\bigr)\,dt.
\]
As $\gamma'(0)=d\psi_0(v_0)$, the integral at $a=b=0$ is
$I$ in the first case and $y'\in\Omega'$ in the second.
In the first case we have used the fact that the quadratic
terms have zero differential at $0$. The integral therefore
stays in the open cone for $a,b$ sufficiently small. Hence
for some $0<\rho_0<\rho$ we have
\[
 \gamma((-\rho_0,\rho_0))\subset S',\qquad
 \gamma(\Delta_{\rho_0}\cap\mathbb H)\subset D'.
\]
Thus $f=\gamma\circ\ell$ takes $V$ into $S'$ and
$V+i\Omega$ into $D'$ near $0$.

Suppose that the image of the germ lies in a hyperplane
defined by a nonzero column $c\in\C^{N+1}$. Since
$f(te)=\gamma(t)$, we have $\Psi(P_\rho(t))c=0$ near the
origin. By the identity theorem this holds for $|t|<\rho_0$
and indeed on the whole disc $\Delta_\rho$. Taking
$t=\rho\tau_j$, we get $\Psi(w_j)c=0$ for $1\le j\le N+1$.
As the rows are linearly independent, $c=0$, a contradiction.
Thus the image of $f$ spans $\mathbb P^N$.
\end{proof}

In the following three examples we take $m>n\ge2$ and $d\ge1$
to be integers.

\subsection*{Square Type I}
If $s=r$, the Shilov boundary is $U(r)$. Its complex tangent
space is zero because it is totally real. In this case the
interval in Theorem~\ref{thm:main} is empty, as
$k(s-r)=(k+1)(s-r)=0$.

We define $f_d:\C^{n\times n}\to\C^{m\times m}$ by
\[
f_d(Z)=\diag\bigl(Z,(\det Z)^dI_{m-n}\bigr),\qquad
Z\in\C^{n\times n}.
\]
We have $|\det Z|\le\|Z\|_{\mathrm{op}}^n$ and
$|\det Z|=1$ for $Z\in U(n)$.

\subsection*{Even-order Type II}
Let $p(Z)=\operatorname{Pf}(Z)$. In this case we take
\[
f_d(Z)=\diag\bigl(Z,p(Z)^dJ_{m-n}\bigr),\qquad
Z\in\Skew_{2n}(\C).
\]
Then $f_d(Z)^t=-f_d(Z)$ and $p(Z)^2=\det Z$. In this case
the Shilov boundary consists of the skew-unitary matrices.

\subsection*{Type III}
We write $\Sym_n(\C)=\{Z\in\C^{n\times n}:Z^t=Z\}$. Recall
from \cite[Section~2.2]{KMS} that
\[
\mathcal D^{\mathrm{III}}_n=\bigl\{Z\in\Sym_n(\C):I_n-ZZ^H>0\bigr\},\qquad
\mathcal S^{\mathrm{III}}_n=\bigl\{Z\in\Sym_n(\C):ZZ^H=I_n\bigr\}.
\]
In this case we take
\[
f_d(Z)=\diag\bigl(Z,(\det Z)^dI_{m-n}\bigr),\qquad
Z\in\Sym_n(\C),
\]
which is the restriction of the map for Type~I. Here
$f_d(Z)^t=f_d(Z)$.

We can check the three examples at once. In fact,
\[
 I-f_d(Z)f_d(Z)^H
 =\diag\bigl(I-ZZ^H,(1-|\det Z|^\nu)I\bigr),\qquad
 \nu=\begin{cases}
 2d&\text{for Types~I and~III},\\
 d&\text{for Type~II}.
 \end{cases}
\]
In the domain the first block is positive definite and the
second is a positive multiple of the identity. On the Shilov
boundary both blocks vanish. The projection onto the first
block is a left inverse of $f_d$. Let $K$ be any nonempty
compact subset of the target domain. For $Z\in f_d^{-1}(K)$
we have
\[
 \|Z\|_{\mathrm{op}}\le\|f_d(Z)\|_{\mathrm{op}}
 \le\max_{W\in K}\|W\|_{\mathrm{op}}<1.
\]
Since the maximum is less than one, the closed ball of this
radius about the origin in the source matrix space lies in
the domain. By continuity $f_d^{-1}(K)$ is closed in this
ball and hence compact. Thus $f_d$ is a proper embedding of
degree $nd$. We can take $d$ arbitrarily large.

We cannot delete a constant unitary block of positive size,
even locally. In fact, the image of an interior point is
still a positive plane after a target automorphism and hence
contains no nonzero null vector.

\subsection*{Type IV}
For $N\ge3$ the Lie ball is
\[
\mathcal D^{\mathrm{IV}}_N=
\bigl\{z\in\C^N:\|z\|^2<1,\ 1-2\|z\|^2+|q_N(z)|^2>0\bigr\},\qquad
q_N(z)=\sum_{j=1}^N z_j^2,
\]
and its Shilov boundary is
\[
\mathcal S^{\mathrm{IV}}_N
=\bigl\{e^{i\theta}x:\theta\in\R,\ x\in\R^N,\ \|x\|=1\bigr\}.
\]
We identify the compact dual with the quadric
\[
Q^N=\bigl\{[a:w:b]\in\mathbb P^{N+1}:ab=q_N(w)\bigr\},
\]
by using the affine chart $j_N(z)=[1:z:q_N(z)]$.
By Xiao and Yuan~\cite[\S2]{XY2018}, every automorphism of
$\mathcal D^{\mathrm{IV}}_N$ extends to a projective linear
transformation of $\mathbb P^{N+1}$ preserving $Q^N$.
In these coordinates a smaller standard Lie ball in
$\mathcal D^{\mathrm{IV}}_M$ is defined by $w_{K+1}=\cdots=w_M=0$
for some $K<M$.

Let $M>N\ge3$ and $t=M-N$. Following the idea of Householder's
orthogonal \mbox{reflections}~\cite{Householder}, set
\[
 v=z_N,\qquad u=\sum_{i=1}^{N-1}z_i^2,\qquad
 q=q_N(z)=u+v^2,\qquad A=v^2-u,\qquad B=-u.
\]
Define $P\colon\C^N\to\C^M$ by
\[
P(z)=\Bigl(\bigl(z_iA^t\bigr)_{i=1}^{N-1},\,
\bigl(2vBA^jq^{t-1-j}\bigr)_{j=0}^{t-1},\,vq^t\Bigr).
\]
Each component of $P$ is homogeneous of degree $2t+1$ and
has real coefficients. From $A-q=2B$ and $A+q=2v^2$ we have
$4v^2B^2=B(A^2-q^2)$. Thus on summing the squares of the
components we have
\[
q_M(P(z))=uA^{2t}+\sum_{j=0}^{t-1}B(A^2-q^2)A^{2j}q^{2t-2-2j}+v^2q^{2t}
=uA^{2t}+B(A^{2t}-q^{2t})+v^2q^{2t}=q^{2t+1}.
\]
For $x\in\R^N$, $P(x)$ is real. Thus
\[
 \|P(x)\|^2=q_M(P(x))=\|x\|^{4t+2},\qquad
 P(e^{i\theta}x)=e^{i(2t+1)\theta}P(x).
\]
For $\|x\|=1$ it follows that
$P(\mathcal S^{\mathrm{IV}}_N)\subset\mathcal S^{\mathrm{IV}}_M$.

Let $L_M$ be the Minkowski functional of the convex circular
domain $\mathcal D^{\mathrm{IV}}_M$~\cite{KZ2006}. For any
$z_0\in\mathcal D^{\mathrm{IV}}_N$, by the Hahn--Banach theorem
we can find a linear functional $\ell\colon\C^M\to\C$ such that
\[
 |\ell(w)|\le L_M(w),\qquad \ell(P(z_0))=L_M(P(z_0)).
\]
On $\mathcal S^{\mathrm{IV}}_N$ we have $L_M(P(z))=1$.
It follows from the definition of the Shilov boundary that
\[
 L_M(P(z_0))=|\ell(P(z_0))|
 \le \max_{z\in\mathcal S^{\mathrm{IV}}_N}|\ell(P(z))|\le1.
\]
If $L_M(P(z_0))=1$, then $\ell\circ P\equiv1$ by the maximum
modulus principle. This is impossible as $P(0)=0$. Hence
$L_M(P(z_0))<1$.

At $e_N=(0,\ldots,0,1)$ we have $A=q=1$ and $dA=dq=2\,dz_N$.
It follows that
\[
 dP_i=dz_i\quad(1\le i<N),\qquad dP_M=(2t+1)dz_N.
\]
Since the minor of $dP_{e_N}$ formed by these $N$ rows is
$2t+1$, by the inverse function theorem we can use
$(P_1,\ldots,P_{N-1},P_M)$ as local coordinates. Thus $P$ is
an embedding near $e_N$.

On the other hand, consider the fiber over the origin.
Let $\xi=(1/2,i/2,0,\ldots,0)$. On the line $\C\xi$ we have
$u=v=0$. In particular, for $0\le\rho<1$,
\[
 P(\rho\xi)=0,\qquad
 1-2\|\rho\xi\|^2+|q_N(\rho\xi)|^2=1-\rho^2.
\]
As $\rho\to1^-$, the points $\rho\xi$ approach a boundary
point. Hence the inverse image of $0$ in the domain is not
compact and therefore $P$ is not proper.

Now we prove that $P_1,\ldots,P_M$ are linearly independent.
Assume that $\sum_{i=1}^M c_iP_i=0$. If we change $z_i$ to
$-z_i$ for a fixed $i<N$, all the other terms remain unchanged.
Subtracting the two identities, we have
\[
 2c_i z_i A^t=0,\qquad c_i=0\quad(1\le i<N).
\]
The remaining components have a common factor $v$. Since
$2B=A-q$, after removing this factor we are left with
\[
(A-q)A^jq^{t-1-j}\quad\text{for }0\le j\le t-1,\qquad q^t.
\]
Adding the first $l$ polynomials to $q^t$, we have for $1\le l\le t$
\[
 q^t+\sum_{j=0}^{l-1}(A-q)A^jq^{t-1-j}=A^lq^{t-l}.
\]
Since $u$ and $v^2$ vary independently, so do $A=v^2-u$
and $q=v^2+u$. Thus the $t+1$ polynomials span the space
with basis $q^t,Aq^{t-1},\ldots,A^t$. They are therefore
linearly independent and $c_N=\cdots=c_M=0$.

Now suppose a hyperplane contains $j_M(P(\mathcal U))$ for
some nonempty open set $\mathcal U\subset\C^N$. We have
\[
 c_0+\sum_{i=1}^M c_iP_i(z)+c_{M+1}q_N(z)^{2t+1}=0
 \qquad(z\in\C^N)
\]
by the identity theorem. Comparing terms of degrees $0$,
$2t+1$ and $4t+2$, we see that all the coefficients are zero,
a contradiction. Thus $j_M(P(\mathcal U))$ spans
$\mathbb P^{M+1}$. As in Xiao and
Yuan~\cite[proof of Theorem~3.2]{XY2018}, if an automorphism
of the target mapped the image into a smaller standard Lie ball,
the inverse image of $w_M=0$ under its projective extension
would be a hyperplane containing $j_M(P(\mathcal U))$, which
is impossible.

Let $\Omega,\Omega'$ be irreducible bounded symmetric domains
with $\rankop\Omega\ge\rankop\Omega'\ge 2$. Tsai \cite{Tsai93,KMS}
proved that if $F:\Omega\to\Omega'$ is a proper holomorphic map,
then $\rankop\Omega=\rankop\Omega'$ and $F$ is a totally geodesic
isometric embedding for the Bergman metrics up to normalization
constants.

We now consider a proper holomorphic map
$F\colon\mathcal D^{\mathrm{IV}}_N\to\mathcal D^{\mathrm{IV}}_M$,
where $M\ge N\ge3$. By composing with an automorphism of the
target we may assume that $F(0)=0$. As both domains are of
rank two, by Tsai's theorem $F$ is totally geodesic.
For any $\theta\in\R$, let
\[
 G(z)=e^{-i\theta}F(e^{i\theta}z).
\]
Since rotations are isometries, $G$ is also totally geodesic.
Moreover, $G(0)=F(0)$ and $dG_0=e^{-i\theta}dF_0 e^{i\theta}=dF_0$.
For any geodesic $\alpha$ with $\alpha(0)=0$, $G\circ\alpha$
and $F\circ\alpha$ have the same initial point and velocity.
By uniqueness, $G$ and $F$ agree on every geodesic through $0$
and hence in a neighborhood of $0$.
Let the Taylor expansion of $F$ at $0$ be $\sum_{j\ge1}F_j$,
where $F_j$ is homogeneous of degree $j$. Comparing the terms
of degree $j$ in $F(e^{i\theta}z)=e^{i\theta}F(z)$, we get
\[
 (e^{ij\theta}-e^{i\theta})F_j=0\qquad(\theta\in\R).
\]
As this holds for every angle, $F_j=0$ for $j\ne1$. Hence
$F(z)=Az$ on $\mathcal D^{\mathrm{IV}}_N$ by the identity
theorem, where $A=dF_0$.

At $0$ the matrices of the two Bergman metrics are diagonal
by invariance under changes of sign of the individual
coordinates. Moreover, the diagonal entries of each matrix
are equal by invariance under permutations. We deduce from
the isometry assertion in Tsai's theorem that $A^HA=cI_N$
for some $c>0$. By properness, $A$ maps boundary points to
boundary points. In particular, for the two points $e_N$
and $\xi$ considered above, we have
\[
 c=\|Ae_N\|^2\le1,\qquad \|A\xi\|^2=c/2<1,\qquad
 1-c+|q_M(A\xi)|^2=0.
\]
The last equality implies that $c\ge1$ and hence $c=1$.

For any real unit vector $x$, we have $Ax$ in the closure
of the Lie ball, from which it follows that
\[
 1\le |q_M(Ax)|\le\|Ax\|^2=1.
\]
By the equality case of the triangle inequality, all the
nonzero coordinates of $Ax$ have the same argument modulo
$\pi$. In particular, $Ae_j=\lambda_j u_j$, where
$|\lambda_j|=1$ and the $u_j$ are real orthonormal vectors.
For $x=(e_1+e_j)/\sqrt2$ with $j>1$ we get
\[
 1=|q_M(Ax)|=\tfrac12|\lambda_1^2+\lambda_j^2|.
\]
Thus $\lambda_j=\pm\lambda_1$. Multiplication by
$\overline{\lambda_1}$ makes all the columns real and leaves
them orthonormal. Hence up to a real orthogonal change of
coordinates in the target we have $F(z)=(z,0)$.

For every $M>N\ge3$, the polynomial $P$ above preserves the
Shilov boundary and is an embedding near $e_N$, but its image
is contained in no such slice.

\section*{Acknowledgements}
The author thanks N.~Mok, S.-Y.~Kim, and S.-C.~Ng for helpful discussions and guidance.

\section*{Declaration of generative AI and AI-assisted technologies
in the manuscript preparation process}
The author used AI to revise the wording, sentence structure and
organization of the manuscript. AI also assisted with the Hopf
arguments and the construction of the example for Type~IV.
The author takes full responsibility for the mathematical arguments
and the accuracy of the final manuscript.

\end{document}